\documentclass[11pt]{article}
\makeatletter
\RequirePackage[a4paper,margin=28mm]{geometry}
\RequirePackage[T1]{fontenc}
\RequirePackage{lmodern}
\RequirePackage{microtype}
\RequirePackage{graphicx}

\RequirePackage{datetime2}
\DTMlangsetup{showdayofmonth=true,style=default}

\long\def\customshortmonth#1{%
  \ifcase#1\or
  Jan.\or Feb.\or Mar.\or Apr.\or May\or June\or
  July\or Aug.\or Sept.\or Oct.\or Nov.\or Dec.\fi
}

\renewcommand{\today}{%
  \customshortmonth{\month}\ \the\day, \the\year
}
\RequirePackage[dvipsnames,svgnames]{xcolor}

\colorlet{mygreen}{Teal}
\definecolor{myblue}{HTML}{2455B2}
\colorlet{myred}{BrickRed}
\colorlet{mypurple}{SlateBlue}
\RequirePackage{tipa}
\DeclareFontFamilySubstitution{T3}{lmr}{cmr}
\DeclareFontFamilySubstitution{T3}{lmss}{cmss}
\DeclareFontFamilySubstitution{T3}{lmtt}{cmtt}

\RequirePackage[font=small,width=0.86\linewidth]{caption}
\RequirePackage{amsmath}
\numberwithin{equation}{section}
\RequirePackage{amssymb}
\RequirePackage{amsthm}
\RequirePackage[only,llbracket,rrbracket]{stmaryrd}

\RequirePackage{tikz}
\RequirePackage{tikz-cd}
\RequirePackage[ruled,vlined,linesnumbered]{algorithm2e}
\SetKwComment{Comment}{$\triangleright$\ }{}
\DontPrintSemicolon
\RequirePackage[shortlabels]{enumitem}
\setlist{itemsep=2pt,topsep=4pt}

\setlistdepth{8}
\renewlist{itemize}{itemize}{8}
\setlist[itemize]{leftmargin=1.35em,labelsep=.4em}
\setlist[itemize,1]{label=\ensuremath{\bullet}}
\setlist[itemize,2]{label=\ensuremath{\circ}}
\setlist[itemize,3]{label=\ensuremath{\vcenter{\hbox{\scalebox{.7}{$\blacksquare$}}}}}
\setlist[itemize,4]{label=\ensuremath{\square}}
\setlist[itemize,5]{label=\ensuremath{\blacklozenge}}
\setlist[itemize,6]{label=\ensuremath{\lozenge}}
\setlist[itemize,7]{label=\ensuremath{\triangleright}}
\setlist[itemize,8]{label=\textendash}

\RequirePackage{booktabs}
\RequirePackage{array}
\RequirePackage{tabularx}
\newcolumntype{Y}{>{\raggedright\arraybackslash}X}

\RequirePackage[square,numbers]{natbib}
\RequirePackage[breaklinks]{hyperref}

\newcommand{\TemplateLinkColors}{%
  \hypersetup{%
    colorlinks=true,
    pdfborder={0 0 0},
    pdfborderstyle={},
    linkcolor=myblue,
    citecolor=myblue,
    urlcolor=myblue%
  }%
}
\TemplateLinkColors

\AddToHook{package/knowledge/after}{\TemplateLinkColors}

\RequirePackage{knowledge}
\knowledgeconfigure{notion}

\knowledgesetvariant\intro{
  namespace=default,
  auto knowledge={notion, scope=document, also now},
}

\knowledgestyle*{intro notion}{italic, color={.}}
\knowledgestyle*{notion}{color=myblue}

\RequirePackage[nameinlink,noabbrev]{cleveref}
\RequirePackage{xurl}
\RequirePackage{aliascnt}

\newtheoremstyle{ega}
  {\topsep}
  {\topsep}
  {\normalfont\itshape}
  {0pt}
  {\normalfont\bfseries}
  {.}
  {0.5em}
  {\thmname{#1~}\thmnumber{#2}\thmnote{\textmd{~({\itshape#3})}}}

\newtheoremstyle{egadefinition}
  {\topsep}
  {\topsep}
  {\normalfont}
  {0pt}
  {\normalfont\bfseries}
  {.}
  {0.5em}
  {\thmname{#1~}\thmnumber{#2}\thmnote{\textmd{~({\itshape#3})}}}

\theoremstyle{egadefinition}

\theoremstyle{ega}

\newaliascnt{theorem}{definition}
\newtheorem{theorem}[theorem]{Theorem}
\aliascntresetthe{theorem}

\newaliascnt{proposition}{definition}

\aliascntresetthe{proposition}

\newaliascnt{lemma}{definition}
\newtheorem{lemma}[lemma]{Lemma}
\aliascntresetthe{lemma}

\newaliascnt{corollary}{definition}
\newtheorem{corollary}[corollary]{Corollary}
\aliascntresetthe{corollary}

\newaliascnt{conjecture}{definition}

\aliascntresetthe{conjecture}

\newaliascnt{problem}{definition}

\aliascntresetthe{problem}

\newaliascnt{convention}{definition}

\aliascntresetthe{convention}

\newaliascnt{remark}{definition}

\aliascntresetthe{remark}

\newaliascnt{hypothesis}{definition}

\aliascntresetthe{hypothesis}

\newaliascnt{notation}{definition}

\aliascntresetthe{notation}

\newaliascnt{axiom}{definition}

\aliascntresetthe{axiom}

\newaliascnt{property}{definition}

\aliascntresetthe{property}

\newaliascnt{exercise}{definition}

\aliascntresetthe{exercise}

\newaliascnt{example}{definition}

\aliascntresetthe{example}

\crefname{definition}{definition}{definitions}
\Crefname{definition}{Definition}{Definitions}
\crefname{theorem}{theorem}{theorems}
\Crefname{theorem}{Theorem}{Theorems}
\crefname{proposition}{proposition}{propositions}
\Crefname{proposition}{Proposition}{Propositions}
\crefname{lemma}{lemma}{lemmas}
\Crefname{lemma}{Lemma}{Lemmas}
\crefname{corollary}{corollary}{corollaries}
\Crefname{corollary}{Corollary}{Corollaries}
\crefname{conjecture}{conjecture}{conjectures}
\Crefname{conjecture}{Conjecture}{Conjectures}
\crefname{convention}{convention}{conventions}
\Crefname{convention}{Convention}{Conventions}
\crefname{remark}{remark}{remarks}
\Crefname{remark}{Remark}{Remarks}
\crefname{hypothesis}{hypothesis}{hypotheses}
\Crefname{hypothesis}{Hypothesis}{Hypotheses}
\crefname{notation}{notation}{notations}
\Crefname{notation}{Notation}{Notations}
\crefname{axiom}{axiom}{axioms}
\Crefname{axiom}{Axiom}{Axioms}
\crefname{property}{property}{properties}
\Crefname{property}{Property}{Properties}
\crefname{exercise}{exercise}{exercises}
\Crefname{exercise}{Exercise}{Exercises}
\crefname{example}{example}{examples}
\Crefname{example}{Example}{Examples}
\RequirePackage{imakeidx}
\makeindex[name=concepts,title=Index of Concepts]
\makeindex[name=symbols,title=Index of Symbols]

\ExplSyntaxOn
\NewDocumentCommand{\NewCommaCommand}{ m m +m }
  {
    \tl_set:Nx \l_tmpa_tl
      {
        \exp_not:N \expandafter
        \exp_not:N \NewDocumentCommand
        \csname \string #1 @aux \endcsname
        { \prg_replicate:nn {#2} { m } }
        { \exp_not:n {#3} }
      }
    \tl_use:N \l_tmpa_tl
    \tl_set:Nx \l_tmpb_tl
      {
        \exp_not:N \NewDocumentCommand
        \exp_not:N #1
        { > { \exp_not:N \SplitArgument { \int_eval:n { #2 - 1 } } { , } } m }
        { \csname \string #1 @aux \endcsname \exp_not:n {##1} }
      }
    \tl_use:N \l_tmpb_tl
  }
\ExplSyntaxOff

\NewDocumentCommand{\define}{O{3} m +m}{%
  \NewCommaCommand{#2}{#1}{#3}%
}

\ExplSyntaxOn
\cs_new_protected:Npn \template_symbol_link:NN #1#2
  {
    \use:e { \exp_not:N #1 [symbol:\cs_to_str:N #2] }
      { \ensuremath{#2} }
  }
\NewDocumentCommand{\kws}{m}
  {
    \template_symbol_link:NN \intro #1
    \index[symbols]{\cs_to_str:N #1 @\ensuremath{#1}|hyperpage}
  }
\NewDocumentCommand{\kls}{m}
  { \template_symbol_link:NN \kl #1 }
\ExplSyntaxOff

\SetKwFunction{Append}{append}
\SetKwFunction{Delete}{delete}
\SetKwProg{Define}{define}{:}{end}

\define[2]\ff{\dfrac{#1}{#2}}

\long\def\li#1#2{{#1}_{#2}}

\long\def\lhi#1#2#3{{#1}_{#2}^{#3}}
\def\lr{\futurelet\lr@tok\lr@dispatch}
\def\lr@dispatch{%
  \ifcat\lr@tok\bgroup
    \let\lr@next\lrgroup
  \else
    \let\lr@next\lr@old
  \fi
  \lr@next}
\def\lr@old#1#2#3{{\left#1 #2 \right#3}}
\ExplSyntaxOn
\cs_new_protected:Npn \lrgroup #1
  {
    \tl_set:Nn \l_tmpa_tl {#1}
    \tl_set:Nx \l_tmpb_tl { \tl_head:V \l_tmpa_tl }
    \tl_set:Nx \l_tmpa_tl { \tl_tail:V \l_tmpa_tl }
    \tl_set:Nx \l_tmpa_tl { \tl_reverse:V \l_tmpa_tl }
    \tl_set:Nx \l_tmpc_tl { \tl_head:V \l_tmpa_tl }
    \tl_set:Nx \l_tmpa_tl { \tl_tail:V \l_tmpa_tl }
    \tl_set:Nx \l_tmpa_tl { \tl_reverse:V \l_tmpa_tl }
    \exp_args:NV \lrleft \l_tmpb_tl
    \tl_use:N \l_tmpa_tl
    \exp_args:NV \lrright \l_tmpc_tl
  }
\cs_new_protected:Npn \lrleft #1 { \left #1 }
\cs_new_protected:Npn \lrright #1 { \right #1 }
\ExplSyntaxOff

\long\def\pair#1{\left\{#1\right\}}

\long\def\floor#1{\left\lfloor #1 \right\rfloor}
\long\def\ceil#1{\left\lceil #1 \right\rceil}

\long\def\abs#1{\left\lvert #1 \right\rvert}

\makeatother

\DeclareMathOperator{\ar}{AR}

\begin{document}
\newgeometry{top=10mm,bottom=18mm,left=28mm,right=28mm}
\title{Anti-Ramsey Numbers of Linear Forests with Even-Order Paths}
\author{
    Duo-Lei Wang\\[0.4em]
    {\small School of Science and Engineering}\\
    {\small The Chinese University of Hong Kong, Shenzhen}\\
    {\small Shenzhen 518172, China}\\[0.3em]
    {\small\href{mailto:duoleiwang@link.cuhk.edu.cn}
              {\texttt{duoleiwang@link.cuhk.edu.cn}}}%
}

\date{}
\maketitle
\vspace{-2em}
\begin{abstract}
The anti-Ramsey number \( \ar( n, H ) \) is the maximum number of colors used in an edge-coloring of \( \li Kn \) containing no rainbow copy of \( H \). The anti-Ramsey numbers of paths have been completely determined. In this paper, we determine \( \ar( n, H ) \) for every disjoint union \( H \) of at least two even-order paths and every \( n \ge \abs{ V( H ) } \). We show that, for fixed \( n \), the anti-Ramsey number of \( H \) depends only on its order and whether it contains an isolated edge. More precisely, let \( \abs{ V( H ) } = 2m \). Put
\[
    \li Km=\dbinom{2m-3}2+1,\quad
    \li Cm=\dbinom{2m-2}2+1,\quad
    \li Lm(n)=(m-2)n-\dbinom{m-1}2+1.
\]
If \( H \) contains an isolated edge, then
\[
    \ar( n, H ) = \ar( n, m\li P2 ).
\]
Otherwise,
\[
    \ar( n,H )=\max\pair{\li Cm,\li Lm(n)}.
\]
For \( m\ge3 \), the matching value is
\[
    \ar( n,m\li P2 )=
    \begin{cases}
        \max\pair{\li Km+1,\li Lm(2m)},& n=2m,\\
        \max\pair{\li Km,\li Lm(n)},& n>2m.
    \end{cases}
\]
For \( m=2 \), it is \( 3 \) at \( n=4 \) and \( 1 \) for \( n\ge5 \).
Theorem 1.1, including the explicit matching value, is formally verified in Lean 4.
\end{abstract}
\noindent{\footnotesize\textit{2020 Mathematics Subject Classification.} Primary 05C55; Secondary 05C35.\par}

\begingroup
\setcounter{tocdepth}{2}
\footnotesize
\linespread{1}\selectfont
\makeatletter
\renewcommand*\l@section[2]{\addvspace{.2em}\@dottedtocline{1}{0em}{1.5em}{\bfseries #1}{\bfseries #2}}
\makeatother
\tableofcontents
\endgroup
\restoregeometry

\section{Introduction}

\subsection{The problem and existing results}

Let \( \li Pk \) denote a path on \( k \) vertices. A graph is rainbow if its edges have pairwise distinct colors. We denote by \( \ar( n,H ) \) the maximum number of colors in an edge-coloring of \( \li Kn \) containing no rainbow copy of \( H \). If \( H\subseteq F \), then for \( n\ge\abs{V(F)} \),
\[
    \ar( n,H )\le\ar( n,F ).
\] A linear forest is a disjoint union of paths. We call a component of order two an isolated edge.

Chen, Li and Tu~\cite{CLT} and Fujita et al.~\cite{FKSS} determined the anti-Ramsey numbers of matchings for \( n>2m \). For \( n=2m \), by the results on perfect matchings~\cite{CLT,FKSS,HY}, we have, for \( m\ge3 \),
\begin{equation}\label{eq-spanning}
    \ar( 2m,m\li P2 )=\max\pair{\dbinom{2m-3}2+2,2m(m-2)-\dbinom{m-1}2+1}.
\end{equation}
For \( m=2 \), we have
\[
    \ar( 4,2\li P2 )=3,
\]
since each of the three pairs of disjoint edges must be monochromatic and the three pairs may have different colors. If \( n\ge5 \), any two incident edges have a common disjoint edge. Thus
\[
    \ar( n,2\li P2 )=1.
\]

Several results closely related to the present paper have appeared as preprints on arXiv. We briefly recall these results below.

Yuan~\cite[Theorem~1]{Yuan2021} determined the anti-Ramsey numbers of paths for all \( n \ge k \ge 5 \). For \( k=2m \), his theorem gives the second equality in~\eqref{eq-two-exact-formulas} below. For completeness, we include a proof of the even-order case in Appendix~\ref{app-even-path}, following Yuan's approach.

For a fixed disjoint union of at least two even-order paths, Xie and Yuan~\cite[Theorem~1.7]{XY} determined the anti-Ramsey number for sufficiently large \( n \). Ghalavand~\cite[Theorem~3.3]{G} proved that a spanning even linear forest with an isolated edge has the same anti-Ramsey number as a perfect matching. We give the argument needed here in Subsection~\ref{ssec-blocker}.

Ghalavand and Wang~\cite[Theorems~1.1 and~1.3]{GW} determined the anti-Ramsey numbers of \( k\li P4\cup t\li P2 \) for \( k,t\ge1 \) and of \( k\li P4 \) for \( k\ge2 \), for every admissible \( n \). We consider the same problem when the components may have different even orders.

\subsection{Main theorem}

Our main result determines the anti-Ramsey numbers of disjoint unions of at least two even-order paths for every admissible host order.

\begin{theorem}
    Let \( F \) be the disjoint union of at least two even-order paths and \( \abs{V(F)}=2m \). For \( n\ge2m \), we have
    \[
        \ar( n,F )=\begin{cases}
        \ar( n,m\li P2 ),\quad\text{if \( F \) contains an isolated edge},\\[0.5em]
        \max\pair{\dbinom{2m-2}2+1,(m-2)n-\dbinom{m-1}2+1},\quad\text{otherwise}.
        \end{cases}
    \]
\end{theorem}

\subsection{Proof outline}

We write \( e(G) \) for the number of edges of \( G \) and \( \delta(G) \) for its minimum degree. A representative graph of a coloring is a spanning graph containing exactly one edge of each color. Every rainbow graph can be extended to a representative graph. If a coloring uses \( q \) colors and \( G \) is any representative graph, deleting a vertex \( v \) leaves at least \( q-\deg_G(v) \) colors, since the remaining edges of \( G \) have distinct colors. We may reduce the number of colors by merging color classes without creating a rainbow copy.

Let \( F \) be the disjoint union of \( k \ge 2 \) even-order paths
\[
    F := P\sb{ 2\li a1 } \cup P\sb{ 2\li a2 } \cup \cdots \cup P\sb{ 2\li ak },
\]
where
\[
    \li a1 \ge \li a2 \ge \cdots \ge \li ak \ge 1.
\]
Let
\[
    m := \lhi\sum{ i = 1 } k \li ai.
\]
Then \( \abs{ V( F ) } = 2m \). Since each component of \( F \) has even order, \( F \) contains a perfect matching. On the other hand, concatenating the components of \( F \) gives a path of order \( 2m \). Thus,
\[
    m\li P2 \subseteq F \subseteq \li P{ 2m }.
\]
By the monotonicity of anti-Ramsey numbers, we have
\[
    \ar( n, m\li P2 )
    \le \ar( n, F )
    \le \ar( n, \li P{ 2m } ).
\]

If \( m = 2 \), then \( F = 2\li P2 \). Hence, we may assume that \( m \ge 3 \). By the results of Chen, Li and Tu~\cite{CLT}, Fujita et al.~\cite{FKSS} and Yuan~\cite[Theorem~1]{Yuan2021}, we have
\begin{equation}
\label{eq-two-exact-formulas}
\begin{aligned}
    \ar( n, m\li P2 ) &=
    \max\pair{ \li Km, \li Lm( n ) },
    && n > 2m, \\
    \ar( n, \li P{ 2m } ) &=
    \max\pair{ \li Cm, \li Lm( n ) + 1 },
    && n \ge 2m \ge 6,
\end{aligned}
\end{equation}
where
\[
    \li Km := \dbinom{ 2m - 3 }2 + 1, \qquad
    \li Cm := \dbinom{ 2m - 2 }2 + 1
\]
and
\[
    \li Lm( n ) := ( m - 2 )n - \dbinom{ m - 1 }2 + 1.
\]
Consequently, for \( n > 2m \), we have
\[
    \max\pair{ \li Km, \li Lm( n ) }
    \le \ar( n, F )
    \le \max\pair{ \li Cm, \li Lm( n ) + 1 }.
\]

Considering the similiarity of \( \li Km \) and \( \li Cm \), according to the Lemma~\ref{lem-clique-lower-bound-of-no-isolated}, we discuss on whether \( F \) has a component isomorphic to \( \li P2 \). If \( F \) contains no isolated edge, according to the Lemma~\ref{lem-clique-lower-bound-of-no-isolated}, we improve the constant term of the lower bound from \( \li Km \) to \( \li Cm \).

\begin{itemize}
\item \( F \) contains no isolated edge.

    As a result, \( m \ge 4 \). Together with the second equality in~\eqref{eq-two-exact-formulas}, we obtain
    \begin{equation}
    \label{eq-main-estimation}
        \max\pair{ \li Cm, \li Lm( n ) }
        \le \ar( n, F )
        \le \max\pair{ \li Cm, \li Lm( n ) + 1 }
    \end{equation}
    for every \( n \ge 2m \). If \( \li Cm > \li Lm( n ) \), then the lower and upper bounds coincide, yielding
    \[
        \ar( n, F ) = \li Cm.
    \]
    Otherwise, we have
    \[
        \li Lm( n )
        \le \ar( n, F )
        \le \li Lm( n ) + 1.
    \]
    Since
    \[
        \li Lm( n ) - \li Cm
        = ( m - 2 )\left( n - \ff{ 5m - 3, 2 } \right) - 1,
    \]
    the inequality \( \li Lm( n ) \ge \li Cm \) holds if and only if
    \[
        n \ge \ff{ 5m - 3, 2 } + \ff{ 1, m - 2 }.
    \]
    Let
    \begin{equation}
    \label{eq-n0}
        \li n0 :=
        \ceil{ \ff{ 5m - 3, 2 } + \ff{ 1, m - 2 } }
        =
        \begin{cases}
            \ff{ 5m - 1, 2 }, & \text{if } m \text{ is odd}, \\[1em]
            \ff{ 5m - 2, 2 }, & \text{if } m \text{ is even}.
        \end{cases}
    \end{equation}
    For \( m\ge5 \), we have
    \[
        \li Lm(\li n0)-\li Cm=
        \begin{cases}
            m-3,&m\text{ odd},\\
            m/2-2,&m\text{ even}
        \end{cases}
        >0.
    \]
    For \( m=4 \) there is equality.

    It remains to prove that
    \[
        \ar( n, F ) \le \li Lm( n )
    \]
    for every \( n \ge \li n0 \).

    Partition the components of \( F \) into two nonempty classes of total orders \( 2a \) and \( 2b \), respectively. Then \( a, b \ge 2 \) and \( a + b = m \). Concatenating the components within each class gives
    \[
        F \subseteq \li P{ 2a } \cup \li P{ 2b }.
    \]
    Therefore,
    \[
        \ar( n, F ) \le \ar( n, \li P{ 2a } \cup \li P{ 2b } ),
    \]
    and it suffices to prove that
    \[
        \ar( n, \li P{ 2a } \cup \li P{ 2b } ) \le \li Lm( n ).
    \]

    When \( m = 4 \), the only possibility is \( F = 2\li P4 \), which was settled by Fang et al.~\cite[Theorem~10]{FGLX}. For \( m \ge 5 \), we establish the desired upper bound by induction on \( n \).

    \medskip
    \noindent
    \textbf{The base case \( n = \li n0 \).}

    We investigate the existence of a rainbow cycle of order \( 2m - 2 \) and the possible attachments of vertices outside the cycle. By suitably splitting the cycle and rearranging its edges, we obtain the two prescribed paths. The cases where \( m \) is odd and even are treated separately in Section~\ref{sec-no-isolated}.

    \medskip
    \noindent
    \textbf{The induction step \( n > \li n0 \).}

    Let
    \[
        H = \li P{ 2a } \cup \li P{ 2b }.
    \]
    Suppose that
    \[
        \ar( n - 1, H ) \le \li Lm( n - 1 ).
    \]
    Since
    \[
        \li Lm( n ) - \li Lm( n - 1 ) = m - 2,
    \]
    it suffices to establish
    \[
        \ar( n, H ) - \ar( n - 1, H ) \le m - 2.
    \]
    To this end, we show that every edge-coloring of \( \li Kn \) containing no rainbow copy of \( H \) has a vertex whose deletion destroys at most \( m - 2 \) colors. Otherwise, every representative has minimum degree at least \( m - 1 \). We prove that this minimum degree condition forces a rainbow path of order \( 2m - 1 \), which can be rearranged to obtain a rainbow copy of \( H \), a contradiction.

\item \( F \) contains an isolated edge.

    Existing work on \( r\li P4 \cup t\li P2 \) of Ghalavand and Wang~\cite{GW} suggests that the presence of an isolated edge may imply
    \[
        \ar( n, F ) = \ar( n, m\li P2 ).
    \]
    Keeping one isolated edge and concatenating the remaining components of \( F \), we obtain
    \[
        m\li P2 \subseteq F \subseteq \li P{ 2m - 2 } \cup \li P2.
    \]
    It follows that
    \[
        \ar( n, m\li P2 )
        \le \ar( n, F )
        \le \ar( n, \li P{ 2m - 2 } \cup \li P2 ).
    \]
    Therefore, it suffices to prove that
    \[
        \ar( n, \li P{ 2m - 2 } \cup \li P2 )
        \le \ar( n, m\li P2 ) = \max\pair{ \li Km, \li Lm(n) }\qquad(n>2m).
    \]

    We establish this inequality in Section~\ref{sec-isolated-edge}. For \( n = 2m \), we use the directed graph argument of Ghalavand~\cite{G}. For \( n > 2m \), we investigate the structure of representative graphs and the blocks containing their longest cycles, and extend the resulting bounds by vertex deletion.

    In this case put
    \[
        \li Dm=\li P{2m-2}\cup\li P2.
    \]
    For \( n>2m \),
    \[
        \li Lm(n)-\li Km=(m-2)\left(n-\ff{5m-7,2}\right).
    \]
    Thus the required upper bound is \( \li Km \) for \( 2m<n\le(5m-7)/2 \) and \( \li Lm(n) \) for \( n>(5m-7)/2 \). Here let \( \li n0 \) be the least \( n\ge2m \) such that
    \[
        \ar( n,m\li P2 )=\li Lm(n).
    \]

    \medskip
    \noindent
    \textbf{The base case \( n=\li n0 \).}
    For \( 2m<n\le\li n0 \), we count the edges in and outside the block containing a longest cycle of a connected representative graph. Together with the spanning result this gives
    \[
        \ar( \li n0,\li Dm )=\li Lm(\li n0).
    \]

    \medskip
    \noindent
    \textbf{The induction step \( n>\li n0 \).}
    Suppose that
    \[
        \ar( n-1,\li Dm )\le\li Lm(n-1).
    \]
    Since
    \[
        \li Lm(n)-\li Lm(n-1)=m-2,
    \]
    it suffices to prove
    \[
        \ar( n,\li Dm )-\ar( n-1,\li Dm )\le m-2.
    \]
    Otherwise every representative graph of an extremal coloring has minimum degree at least \( m-1 \). In Subsection~\ref{ssec-vertex-deltion-Dm}, we keep one edge apart and replace a vertex of the path to avoid its color.
\end{itemize}

\begin{proof}[Proof of the main theorem]
If \( F \) contains no isolated edge, the above reduction, Lemmas~\ref{lem-clique-lower-bound-of-no-isolated} and~\ref{lem-linear-lower-bound}, and Theorem~\ref{thm-two-paths-ge-P4} give the equality. Otherwise apply Theorem~\ref{thm-ar-of-even-linear-forest-isolated}.
\end{proof}

\section{Construction of lower bound}
\label{sec-construction-lower-bound}

In this section, we build the lower bounds used in the proof.  
Throughout this section let \( m\ge2 \) and \( n\ge2m \).

\subsection{Clique lower bound}

The clique construction and the linear construction for matchings appear in~\cite[Figure~1]{FKSS}. A related clique construction for \( k\li P4 \) was used in our previous work~\cite[Section~4]{GW}. We adapt these constructions to obtain the following lower bounds.

\begin{lemma}
    [Clique lower bound]
    \label{lem-clique-lower-bound}
    Let \( F \) be a linear forest on \( 2m \) vertices with no isolated vertices, denote 
    \[
        \li Km
        := \dbinom{ 2m - 3 } 2 + 1
    \]
    Then
    \[
        \li Km\le\ar( n,F ).
    \]
\end{lemma}
\begin{proof}
    Let \( S \subseteq V(\li Kn) \) and \( \abs{S} = 2m - 3 \). Coloring all the edges of \( \li Kn[S] \) with distinct colors and all the remaining edges with an additional same color. The coloring has exactly
    \[
        \dbinom{ 2m - 3 } 2 + 1
    \]
    colors. Claim that the coloring avoid rainbow \( F \). To see this, considering \( F \) has at most \( 2m - 3 \) vertices on \( S \), thus three vertices outside \( S \). Since \( F \) contains no isolated vertices, there has at least two edges who use those three vertices to have the same additional color. Thus the coloring avoids \( F \), which means
    \[
        \li Km \le \ar( n, F )
    \]
\end{proof}

\begin{lemma}
    [Clique lower bound]
    \label{lem-clique-lower-bound-of-no-isolated}
    Let \( F \) be a linear forest on \( 2m \) vertices with neigher isolated vertices nor isolated edge, denote 
    \[
        \li Cm 
        := \dbinom{ 2m - 2 } 2 + 1
    \]
    then
    \[
        \li Cm  
        \le \ar( n, F ) 
    \]
\end{lemma}
\begin{proof}
    Let \( S \subseteq V(\li Kn) \) and \( \abs{S} = 2m - 2 \). Use the same way of Lemma~\ref{lem-clique-lower-bound} to color, we have 
    \[
        \dbinom{ 2m - 2 } 2 + 1
    \]
    colors. Since \( F \) contains neigher isolated vertices nor isolated edge, it has at least two edges to use the remaining \( 2 \) vertices outside \( S \) to have the same additional color. Thus
    \[
        \li Cm \le \ar( n, F )
    \]
\end{proof}

\subsection{Linear lower bound}

\begin{lemma}
    [Linear lower bound]
    \label{lem-linear-lower-bound}
    Let \( F \) be a linear forest on \( 2m \) vertices with only even order paths, for \( m \ge 3, n \ge 2m \), denote
    \[
        \li Lm(n) := (m - 2)n - \dbinom{ m - 1 } 2 + 1
    \]
    then we have
    \[
        \li Lm(n) 
        \le \ar( n, F )
    \]
\end{lemma}
\begin{proof}
    Let \( S \subseteq V(\li Kn) \) and \( \abs{S} = m - 2 \). Coloring all the edges have at least one vertex of \( S \) with distinct colors and all the ramining edges with a same additional color. As a reulst there are 
    \[
        \dbinom{ m - 2 } 2
    \]
    colors inside \( S \) and
    \[
        (m - 2)(n - ( m - 2 )) + 1
    \]
    colors outside \( S \). We claim that such a coloring avoid rainbow \( F \). To see this, considering that there are at most \( m - 2 \) edges of a fixed perfect matching of \( F \) meeting \( S \), there are at least \( 2 \) edges of \( F \) have the same additional color. Thus the coloring avoid rainbow \( F \). As a result, 
    \[
        \dbinom{ m - 2 } 2 + ( m - 2 )( n - m + 2 ) + 1
        \le \ar( n, F ),
    \]
    which means
    \[
        (m - 2)n 
        + (m - 2)\left[ \ff{ m - 3, 2 } - ( m - 2 ) \right] + 1
        \le \ar( n, F ).
    \]
    Thus,
    \[
        \li Lm(n) \le \ar( n, F )
    \]
\end{proof}

\begin{corollary}
    [Lower bound of two even paths]
    \label{lem-lower-bound-of-two-paths}
    Let \( a, b \ge 2 \), \( a + b = m \) and \( n \ge 2m \), then
    \[
        \max\pair{ \li Cm, \li Lm(n) }
        \le 
        \ar( n, \li P{2a} \cup \li P{2b} ).
    \]
\end{corollary}
\begin{proof}
    Let
    \[
        F=\li P{2a}\cup\li P{2b}.
    \]
    Since \( F \) contains neigher isolated vertices nor isolated edges, according to the Lemma~\ref{lem-clique-lower-bound-of-no-isolated}, we have
    \[
        \li Cm \le \ar( n, F )
    \]
    Combine the result of Lemma~\ref{lem-linear-lower-bound}, we get
    \[
        \max\pair{ \li Lm(n), \li Cm } \le \ar( n, F ).
    \]
\end{proof}

\section{Two paths of order at least four}
\label{sec-no-isolated}

In this section, we prove the following theorem
\begin{theorem}
    [Two paths of order at least four]
    \label{thm-two-paths-ge-P4}
    Let \( a, b \ge 2 \) be integers and \( m = a + b \). For every \( n \ge 2m \), we have
    \[
        \ar( n, \li P{2a} \cup \li P{2b} )
        = \max\pair{ \li Cm, \li Lm(n) }
    \]
\end{theorem}

\noindent\textbf{Proof outline.}
If \( \li Lm(n)+1\le\li Cm \), the bounds in~\eqref{eq-main-estimation} coincide. Otherwise we have to save one color. At the first order \( \li n0 \) with \( \li Lm(n)\ge\li Cm \), we use cycle splitting in Subsection~\ref{ssec-cycle-splitting} after settling \( 2\li P4 \) separately. For \( n>\li n0 \), we use vertex deletion in Subsection~\ref{ssec-vertex-deletion}.
\begin{proof}
    Denote
    \[
        F = \li P{2a} \cup \li P{2b}
    \]
    for simplification, recall the Equation~\ref{eq-main-estimation}, we have
    \begin{equation}
    \label{eq-inequatliy-two-even-path}
        \max\pair{ \li Cm, \li Lm(n) }
        \le \ar( n, \li P{2a} \cup \li P{2b} )
        \le \max\pair{ \li Cm, \li Lm(n) + 1 }
    \end{equation}
    Recall that
    \[
        \li Cm - \li Lm(n) = ( m - 2 )\lr({ \ff{ 5m - 3, 2 } - n }) + 1
    \]
    Denote
    \[
        \li n0 = \floor{ \ff{ 5m - 1, 2 } }
    \]
    to be the smallest number such that \( \li Lm(n) \ge \li Cm \). We discuss on \( n \).
    \begin{itemize}
    \item \( 2m \le n < \li n0 \). Then
    \[
        \li Cm > \li Lm(n),
    \]
    which immediately implies 
    \[
        \li Cm
        \le \ar( n, \li P{2a} \cup \li P{2b} )
        \le \li Cm.
    \]
    Thus
    \[
        \ar( n, \li P{2a} \cup \li P{2b} ) = \li Cm,
    \]
    which implies the inequality Equation~\ref{eq-inequatliy-two-even-path}.

    \item \( n \ge \li n0 \). Then
    \[
        \li Lm(n) \ge \li Cm,
    \]
    we have the inequality to be
    \[
        \li Lm(n) \le \ar( n, \li P{2a} \cup \li P{2b} ) \le \li Lm(n) + 1.
    \]
    It's suifficient to prove
    \[
        \ar( n, \li P{2a} \cup \li P{2b} ) \le \li Lm(n).
    \]
    Induce on \( n \).
    When \( m = 4 \), we have the theorem holds from Fang et al~\cite{FGLX}. For \( m\ge5 \),
    \[
        \li Lm(\li n0)>\li Cm
    \]
    by~\eqref{eq-n0}, and \( \li n0>2m \).
    \begin{itemize}
    \item \textbf{Base step.}
    When \( n = \li n0 \), recall that 
    \[
        F = \li P{2a} \cup \li P{2b},\quad
        a \ge b \ge 2,\quad
        a + b = m
    \]
    We prove 
    \[
        \ar( \li n0, F ) \le \li Lm(n)
    \]
    Recall that \( \li n0 \) is the smallest number to make \( \li Lm(n) > \li Cm \), thus
    \[
        \ar( \li n0 - 1, F ) = \li Cm
    \]
    For a contradiction, assume
    \[
        \ar( n, F ) \ge \li Lm(n) + 1.
    \]
    There exists a coloring to with \( \li Lm(n) + 1 \) colors to be rainbow-\( F \)-free, which means the deletion is also \( F \) free. Let \( G \) be any representative graph of this coloring. For every vertex \( v \), we have
    \[
        \li Lm(n) + 1 - \deg\sb{G}(v) \le \ar( \li n0 - 1, F ) = \li Cm
    \]
    Thus
    \[
        \deg\sb{G}(v) \ge \li Lm(n) + 1 - \li Cm
    \]
    According to the definition, we have
    \[
        \delta(G) \ge (m - 2)( \li n0 - \ff{ 5m - 3, 2 } )
    \]
    Discussion on \( m \), we know that
    \[
        \delta(G) \ge d = \begin{cases}
            m - 2, & m \text{ is odd } \\[1em]
            \ff{ m, 2 } - 1, & m \text{ is even }\\
        \end{cases}
    \]
    In Subsection~\ref{ssec-cycle-splitting} we prove the required cycle and attachment properties, treating the small orders separately. In the odd case, whenever every outside vertex has a neighbor on the cycle of order \( 2m-2 \), splitting the cycle gives
    \[
        m - 2 \le \delta(G) \le m - 3
    \]
    which is a contradiction. We close the even case by constructing a rainbow \( F \).

    \item \textbf{Inductive step.}
    Let \( n>\li n0 \).
    If the inequality
    \[
        \ar( n - 1, \li P{2a} \cup \li P{2b} ) \le \li Lm(n - 1)
    \]
    holds, we prove
    \[
        \ar( n, \li P{2a} \cup \li P{2b} ) \le \li Lm(n)
    \]
    holds by contradiction. Assume
    \[
        \ar( n, \li P{2a} \cup \li P{2b} ) \ge \li Lm(n) + 1,
    \]
    which means there exists a rainbow-\( F \)-free coloring to have at least \( \li Lm(n) + 1 \) colors. Deletion of arbitrary vertex \( v \in \li Kn \) makes also a rainbow-\( F \)-free coloring on \( \li K{n - 1} \). Take an extremal such coloring and let \( G \) be any representative graph. Thus
    \[
        \ar( n, F ) - \deg\sb{G}(v) 
        \le \ar( n - 1, F ) \le \li Lm(n - 1),
    \]
    which implies
    \[
        \li Lm(n) + 1 - \deg\sb{G}(v) \le \li Lm(n - 1)   
    \]
    As a result, 
    \[
        \deg\sb{G}(v) \ge \li Lm(n) + 1 - \li Lm(n - 1) = ( m - 1 )
    \]
    Consequently, every representative graph \( G \) has
    \[
        \delta(G) \ge m - 1
    \]
    According to the Lemma~\ref{lem-min-deg-force-long-path}, there exists a \( \li P{ 2m - 1 } \) in some representative graph \( G \), which still satisfies \( \delta(G)\ge m-1 \). With the result of Lemma~\ref{lem-long-path-splitting}, such a path forces a rainbow \( \li P{2a} \cup \li P{2b} \).

    \end{itemize}

    \end{itemize}
\end{proof}

\subsection{Forcing two rainbow paths from a cycle}
\label{ssec-cycle-splitting}

\noindent\textbf{The partition formula.}
For a partition \( \mathcal P \) of the vertices let \( r(\mathcal P) \) count the colors on crossing edges. If \( f \) is the maximum number of edges of a rainbow forest, then by Edmonds's matroid intersection theorem~\cite{Edmonds},
\begin{equation}\label{reserveeven:eq:intersection}
    f=\min_{\mathcal P}\pair{n-\abs{\mathcal P}+r(\mathcal P)}.
\end{equation}
Indeed, by Suzuki's criterion~\cite{SuzukiForest}, \( n-f \) is the maximum, over all color sets, of the number of components left after deleting the colors minus the number of deleted colors. The resulting component partition has only deleted colors on its crossing edges. Conversely, deleting the crossing colors of any partition leaves at least as many components as parts. This proves the formula.

Take a maximum rainbow forest and a minimizing partition. At most \( n-\abs{\mathcal P} \) forest edges are internal and at most \( r(\mathcal P) \) are crossing, so both bounds are attained. Thus each part is spanned by a tree, and every crossing color occurs on a crossing edge of the forest. Represent each remaining color once within a part. This gives connected graphs within the parts, jointly rainbow and avoiding all crossing colors. If there is no connected representative graph, then
\[
    f\le n-2,\quad\text{so}\quad r(\mathcal P)\le\abs{\mathcal P}-2.
\]

    Interchanging \( a \) and \( b \) if necessary, let \( 2 \le a \le b \). Suppose \( m = a+b \ge 5 \) and a coloring of \( \li K{n_0} \) with \( \li Lm( \li n0 ) + 1 \) colors avoids a rainbow
    \[
        F = \li P{2a} \cup \li P{2b}.
    \]
    Recall that each vertex has at least
    \[
        \li Lm( \li n0 ) + 1 - \li Cm
    \]
    colors which disappear on deleting it. Thus every representative graph \( G \) has minimum degree at least \( m - 2 \) for odd \( m \) and at least \( m/2 - 1 \) for even \( m \). Also \( G \) contains no \( \li P{2m} \).

\begin{lemma}[Cycle splitting]\label{lem-cycle-attachments}
    If \( G \) contains a cycle of order \( 2m - 2 \) and every vertex outside the cycle has a neighbor on it, then the outside vertices form an independent set in \( G \) and each has degree at most \( m - 3 \). Moreover, each edge of \( \li K{n_0} \) between two outside vertices has the color of an edge on the cycle.
\end{lemma}
\begin{proof}
    If an edge of \( G \) joins two outside vertices, follow it by an edge to the cycle and then traverse all the vertices of the cycle. We obtain a \( \li P{2m} \), a contradiction. Thus the outside vertices form an independent set. Since \( G \) is connected and \( \li n0 \ge 2m \), a cycle of order \( 2m-1 \) would also give a \( \li P{2m} \) by adding an edge from outside. Therefore no outside vertex has two consecutive neighbors on the cycle.

    Let \( x \) be any outside vertex and choose another outside vertex \( y \). Since \( \deg_G(x) \ge 2 \), there exists an edge of \( G \) joining \( x \) to the cycle whose color differs from that of \( xy \). If the color of \( xy \) is absent from the cycle, starting with \( y,x \) and using this edge and all vertices of the cycle gives a rainbow \( \li P{2m} \). Thus the color of \( xy \) occurs on the cycle.

    Number the vertices of the cycle by \( 0,1,\ldots,2m-3 \) in cyclic order so that the edge \( 01 \) has the color of \( xy \). If \( x \) is adjacent in \( G \) to any of the four vertices in the first column below, start with \( y,x \) and follow the indicated arc. Take the complementary arc as the other path.
    \[
        \begin{array}{ccc}
        \toprule
        \text{Neighbor}&\text{Direction}&\text{Order of the arc}\\
        \midrule
        0&\text{decreasing}&2a-2\\
        1&\text{increasing}&2a-2\\
        2a-2&\text{decreasing}&2a-2\\
        2a+1&\text{increasing}&2b-2\\
        \bottomrule
        \end{array}
    \]
    The first arc starts at the indicated neighbor and is read cyclically. For example, the last row uses the vertices from \( 2a+1 \) up to \( 2m-3 \), followed by \( 0 \). In each case the two paths have orders \( 2a \) and \( 2b \), possibly in reverse order, and neither arc uses \( 01 \). All their edges except \( xy \) lie in \( G \), so we obtain a rainbow \( F \), a contradiction.

    Thus \( x \) has no neighbor among \( 0,1,2a-2,2a+1 \). It has at most one neighbor in each of the \( m-2 \) pairs
    \[
        (2,3),\ (4,5),\ \ldots,\ (2m-4,2m-3).
    \]
    If it has one neighbor in each pair, then \( 2a-1 \) and \( 2a \) are both neighbors, a contradiction.
\end{proof}

If some outside vertex has no neighbor on the cycle, it belongs to a component disjoint from the cycle. Indeed, a shortest path of length at least two from an outside vertex to the cycle gives a \( \li P{2m} \) by using its last two edges followed by all vertices of the cycle. Any component disjoint from the cycle has at least \( \delta(G)+1 \) vertices.

We recall two bounds for the number of edges in a \( 2 \)-connected graph. Let \( H_{N,k,z} \) consist of a clique of order \( k-z \) and \( N-k+z \) independent vertices, each joined to the same \( z \) vertices in the clique. Put
\[
    h( N,k,z ) = e( H_{N,k,z} ) = \dbinom{k-z}2 + z(N-k+z).
\]
If a \( 2 \)-connected graph of order \( N \ge k \ge 5 \) contains no cycle of order at least \( k \), then by Kopylov~\cite{Kop} its number of edges is at most
\begin{equation}\label{eq-cycle-kopylov}
    \max\pair{ h( N,k,2 ), h( N,k,\floor{ (k-1)/2 } ) }.
\end{equation}
For odd \( k \ge 9 \), let
\[
    t=(k-1)/2.
\]
Under the same hypotheses, if the number of edges is greater than
\begin{equation}\label{eq-cycle-stability}
    \max\pair{ h( N,k,3 ), h( N,k,t-1 ) },
\end{equation}
then the graph is a subgraph of \( H_{N,k,2} \) or \( H_{N,k,t} \) by F\"uredi et al.~\cite[Theorem~2.3]{FKLV}.

\medskip
\noindent\textbf{Odd \( m \).}
Here
\[
    \li n0=(5m-1)/2\quad\text{and}\quad e(G)=\li Lm( \li n0 )+1=2(m-1)^2.
\]
If all outside vertices have a neighbor on a cycle of order \( 2m-2 \), then Lemma~\ref{lem-cycle-attachments} gives
\[
    m-2 \le \delta(G) \le m-3,
\]
a contradiction.

Suppose first that \( m \ge 11 \). We show that \( G \) is \( 2 \)-connected. We count each bridge with its endpoints as a block of order two. If \( G \) is disconnected, each component has at least \( m-1 \) vertices. Thus every block misses at least \( m-1 \) vertices. If \( G \) is connected and has a cut vertex, fix any block and take a different leaf block in the block-cut tree. Every vertex of this leaf block except its unique cut vertex has all its neighbors there. Hence the leaf block has at least \( m-1 \) vertices, at least \( m-2 \) of which lie outside the fixed block. In either case, writing \( b_i \) for the block orders, we have
\[
    b_i-1 \le \li n0-m+1, \qquad \sum_i ( b_i-1 ) \le \li n0-1.
\]
The second inequality follows by adding successive blocks at their cut vertices in each component. Since \( \binom{x+1}2 \) has increasing successive differences, transferring one unit from a smaller summand to a larger one until the latter reaches the upper bound can only increase the resulting upper bound on the number of edges. As
\[
    \li n0-m+1 > (\li n0-1)/2,
\]
we get
\[
    e(G) \le \sum_i \dbinom{b_i}2
    \le \dbinom{\li n0-m+2}2 + \dbinom{m-1}2
    = \frac{13m^2+11}{8}.
\]
This is less than \( 2(m-1)^2 \) by
\[
    (3m^2-32m+5)/8>0
\]
for \( m\ge11 \), a contradiction. Thus \( G \) is \( 2 \)-connected.

A cycle of order at least \( 2m \) contains a \( \li P{2m} \), and one of order \( 2m-1 \) can be extended to a \( \li P{2m} \) since \( G \) is connected. For \( k=2m-2 \), the two terms in~\eqref{eq-cycle-kopylov} are
\[
    h( \li n0,k,2 )=2m^2-8m+17,\qquad
    h( \li n0,k,m-2 )=\li Lm( \li n0 ).
\]
Both are less than \( e(G) \). Thus there is a cycle of order \( 2m-2 \). By connectedness every outside vertex has a neighbor on the cycle, as required.

For the remaining odd values and for \( m=6 \), we use the anti-Ramsey number of a cycle \( \li{\mathcal C}j \) of order \( j \) determined by Montellano-Ballesteros and Neumann-Lara~\cite{Cycle}. For \( N\ge j\ge3 \), write
\[
    N=q(j-1)+r,\qquad 0\le r<j-1.
\]
Then
\[
    \ar( N,\li{\mathcal C}j ) = q\dbinom{j-1}2 + \dbinom r2 + \ceil{ N/(j-1) }-1.
\]
In particular,
\[
\begin{aligned}
    \ar(11,\li{\mathcal C}8)&=28, & \ar(14,\li{\mathcal C}{10})&=47,\\
    \ar(17,\li{\mathcal C}{12})&=71, & \ar(22,\li{\mathcal C}{16})&=127.
\end{aligned}
\]
When \( m=7,9 \), the colorings use \( 72,128 \) colors, respectively. Thus there is a rainbow cycle of order \( 2m-2 \). Extend the cycle to a representative graph \( G \). There are only
\[
    (m+3)/2<m-1
\]
vertices outside the cycle, so there is no component disjoint from it. Lemma~\ref{lem-cycle-attachments} gives the contradiction.

When \( m=5 \), we have \( F=\li P4\cup\li P6 \) and \( 32 \) colors on \( \li K{12} \). If deleting some vertex leaves at least \( 29 \) colors, take a rainbow cycle of order eight in the remaining graph and extend it to a representative graph on all twelve vertices. A component disjoint from the cycle has at least four vertices since \( \delta(G)\ge3 \). Thus it must be a clique on the four outside vertices. We obtain a \( \li P4 \) in this clique and a \( \li P6 \) on the cycle. Otherwise all outside vertices have neighbors on the cycle and Lemma~\ref{lem-cycle-attachments} applies. If every deletion leaves at most \( 28 \) colors, then every representative graph has minimum degree at least
\[
    32-28=4.
\]
Lemma~\ref{lem-long-path-splitting} in Subsection~\ref{ssec-vertex-deletion} now gives a rainbow \( F \), a contradiction. Its proof uses only the minimum degree hypothesis and is independent of this base case.

\medskip
\noindent\textbf{Even \( m \).}
Now
\[
    \begin{aligned}
        \li n0&=5m/2-1,\qquad e(G)=\li Lm( \li n0 )+1=2m^2-9m/2+3\\
        &\text{and}\qquad \delta(G)\ge m/2-1.
    \end{aligned}
\]

Suppose first that \( m\ge8 \). We show that there exists a connected representative graph. By~\eqref{reserveeven:eq:intersection}, or the rainbow spanning tree criterion of Akbari and Alipour~\cite{AA} and Suzuki~\cite{Suzuki}, it suffices to show that every partition into \( k \) nonempty parts has at least \( k-1 \) colors on the edges between parts.

Suppose that there are at most \( k-2 \) such colors. For a part of order \( p \le m/2-1 \), each vertex has at least \( m/2-1 \) colors which disappear on deleting it. At most \( p-1 \) of these colors occur inside the part at this vertex. Thus the part gives at least
\[
    p( m/2-p ) \ge m/2-1
\]
incidences between vertices and disappearing colors on edges between parts. A color which disappears on deleting either of two vertices occurs only on their common edge. Hence each color is counted at most twice over all parts. If there are \( r \) parts of order at most \( m/2-1 \), then
\[
    (m/2-1)r\le 2(k-2).
\]
If there are at most two larger parts, then
\[
    k\le r+2\quad\text{and}\quad (m/2-1)r\le2r.
\]
Since \( m/2-1\ge3 \), we have
\[
    r=0\quad\text{and}\quad k\le2,
\]
impossible for such a partition of a complete graph.

Thus there are at least three parts of order at least \( m/2 \). Merge the parts into three groups, each containing one such part. There are still at most
\[
    k-2\le\li n0-2
\]
colors between the groups. By convexity, putting all vertices in excess of \( m/2 \) per group into one group gives the upper bound
\[
    \dbinom{3m/2-1}2 + 2\dbinom{m/2}2 + \li n0-2
\]
on the number of colors. This is less than \( \li Lm( \li n0 )+1 \) by
\[
    5m^2/8-17m/4+5>0,
\]
a contradiction. Extend a rainbow spanning tree to a representative graph \( G \).

Suppose \( G \) has a cut vertex. Take any cycle of order \( j \). It lies in a single block. Take a different leaf block and denote its unique cut vertex by \( v \). A longest path starting at \( v \) in this leaf block has at least \( m/2-1 \) edges, since all neighbors of its other endpoint are in the block and on the path. A shortest path from \( v \) to the cycle, possibly of length zero, avoids the other vertices of the leaf block and meets the cycle only at its end. Following the first path backwards, the shortest path and all vertices of the cycle gives a path on at least \( j+m/2-1 \) vertices. Thus
\[
    j\le3m/2.
\]

By Woodall~\cite{Woodall}, a graph of order
\[
    N=1+q(k-2)+r,\qquad 0\le r<k-2,
\]
with no cycle of order at least \( k\ge3 \) has at most
\[
    q\dbinom{k-1}2+\dbinom{r+1}2
\]
edges. Here
\[
    k=3m/2+1,\qquad N=\li n0,\qquad q=1\quad\text{and}\quad r=m-1.
\]
Thus
\[
    e(G) \le \dbinom{3m/2}2 + \dbinom m2.
\]
The difference from \( \li Lm( \li n0 )+1 \) is
\[
    3m^2/8-13m/4+3>0
\]
for \( m\ge8 \), a contradiction. Hence \( G \) is \( 2 \)-connected.

As in the odd case, there is no cycle of order at least \( 2m-1 \). For \( k=2m-2 \), the terms in~\eqref{eq-cycle-kopylov} are now
\[
    2m^2-8m+16\quad\text{and}\quad \li Lm( \li n0 ),
\]
both less than \( e(G) \). Thus there is a cycle of order \( 2m-2 \), and by connectedness every outside vertex has a neighbor on it.

\begin{lemma}\label{lem-even-cycle-exchange}
    For even \( m\ge6 \), no representative graph of the assumed coloring contains a cycle of order \( 2m-2 \) such that every outside vertex has a neighbor on it.
\end{lemma}
\begin{proof}
    Suppose otherwise and let \( X \) be the set of \( m/2+1 \) outside vertices. By Lemma~\ref{lem-cycle-attachments}, \( X \) is independent in \( G \), each vertex of \( X \) has between \( m/2-1 \) and \( m-3 \) neighbors on the cycle and every edge of \( \li K{n_0} \) inside \( X \) has a color on the cycle. Since \( G \) is connected and contains no \( \li P{2m} \), no cycle has order at least \( 2m-1 \).

    Suppose first that some vertex of \( X \) has degree at least three, which always holds for \( m\ge8 \). Keep this vertex and delete two other vertices of \( X \) to obtain \( G' \). Each remaining outside vertex has at least two neighbors on the cycle. Thus deleting any one vertex leaves \( G' \) connected. Apply~\eqref{eq-cycle-stability} with
    \[
        N=\li n0-2\ge k=2m-1\quad\text{and}\quad t=m-1.
    \]
    We have
    \begin{align*}
        e(G') &\ge \li Lm( \li n0 )+1-2(m-3)=2m^2-13m/2+9,\\
        h(N,k,t-1)&=2m^2-13m/2+8,\\
        h(N,k,3)&=2m^2-15m/2+13.
    \end{align*}
    Thus the two differences are at least \( 1 \) and \( m-4 \), respectively, and both are positive.

    In \( H_{N,k,2} \), each vertex outside the clique of order \( 2m-3 \) has the same two neighbors. A cycle containing two such vertices must have order four, since these vertices use both edges of the cycle at each common neighbor. Thus a cycle of order \( 2m-2 \) uses the whole clique and one more vertex. This leaves only vertices of degree at most two outside the cycle, contrary to the choice of the retained vertex.

    In \( H_{N,k,t} \), deleting the \( t \) common neighbors leaves an independent set since
    \[
        k-2t=1.
    \]
    The cycle of order \( 2t \) must therefore alternate between the \( t \) common neighbors and \( t \) vertices of this independent set. The edges of \( G \) on the cycle vertices all survive in \( G' \). By Lemma~\ref{lem-cycle-attachments}, there are at least
    \[
        \li Lm( \li n0 )+1-(m/2+1)(m-3)=3m^2/2-4m+6
    \]
    such edges. Hence the number of missing edges between the two alternating classes is at most
    \[
        \dbinom{m-1}2 + (m-1)^2 - (3m^2/2-4m+6) = m/2-4.
    \]
    This is impossible for \( m=6 \).

    For \( m\ge8 \), choose distinct \( x,y\in X \) and number the cycle from \( 0 \) to \( 2m-3 \) so that \( 01 \) has the color of \( xy \). For each odd \( i=3,5,\ldots,2m-5 \), consider the pair of edges \( 0i \) and \( 1(i+1) \) between the alternating classes. There are \( m-3 \) pairs with no edge in common, more than the number of missing edges. Take a pair present in \( G \). Replacing \( 01 \) and \( i(i+1) \) by these two edges gives the cycle
    \[
        0,\ i,\ i-1,\ldots,1,\ i+1,\ i+2,\ldots,2m-3,\ 0.
    \]
    This cycle omits the color of \( xy \). Start with \( x,y \), take an edge of \( G \) from \( y \) to the new cycle and traverse all its vertices. All edges used after \( xy \) are distinct edges of \( G \) different from \( 01 \). Thus we obtain a rainbow \( \li P{2m} \), a contradiction.

    It remains that \( m=6 \) and all four outside vertices have degree two. The ten cycle vertices span
    \[
        48-8=40
    \]
    edges in \( G \), so only five are missing. Choose \( x,y \) and number the cycle as above. Use all seven pairs \( 0i,1(i+1) \) for \( i=2,3,\ldots,8 \). Each missing edge belongs to at most one pair. Again one pair is present, giving the same contradiction.
\end{proof}

This proves the even case for \( m\ge8 \). When \( m=6 \), we have \( 48 \) colors on \( \li K{14} \). Since
\[
    \ar(14,\li{\mathcal C}{10})=47,
\]
we can extend a rainbow cycle of order ten to a representative graph \( G \). If all outside vertices have a neighbor on the cycle, Lemma~\ref{lem-even-cycle-exchange} applies. Otherwise a component disjoint from the cycle has at least three vertices since \( \delta(G)\ge2 \). Hence the component containing the cycle has order ten or eleven.

If its order is ten, at most six edges lie outside, so at least \( 42 \) of the \( 45 \) pairs on the cycle vertices are edges. Choose an edge \( yv \) of \( \li K{14} \) with \( y \) outside the cycle and \( v \) on it. Delete the representative of its color. At least one outside edge at \( y \) remains. If the cycle loses an edge, number that edge \( 01 \). Since at most three other edges are missing, one of the seven pairs in the last paragraph of the preceding proof survives. Thus the ten vertices still admit a cycle. Follow the surviving edge into \( y \), cross to \( v \) and traverse the cycle. This gives a rainbow \( \li P{12} \), a contradiction.

If its order is eleven, the other three vertices form a triangle by the minimum degree condition. The component of order eleven has \( 45 \) edges. Choose a vertex \( v \) of maximum degree there, so
\[
    \deg_G(v)\ge9,
\]
and choose any vertex \( y \) in the triangle. Let \( f \) be the representative of the color of \( vy \). We use the path extremal theorem of Faudree and Schelp~\cite{FS} and Kopylov~\cite{Kop}. For
\[
    N=q(j-1)+r,\qquad 0\le r<j-1,
\]
the maximum number of edges in a graph of order \( N \) without a \( \li Pj \) is
\[
    \operatorname{ex}( N,\li Pj )=q\dbinom{j-1}2+\dbinom r2.
\]
In particular,
\[
    \operatorname{ex}(10,\li P9)=29,\qquad \operatorname{ex}(10,\li P8)=24\quad\text{and}\quad \operatorname{ex}(9,\li P8)=22.
\]

If \( f \) lies in the triangle, then after deleting \( f \) there is still an edge of the triangle ending at \( y \). Removing \( v \) from the component of order eleven leaves at least \( 35 \) edges, so there is a \( \li P9 \). Since \( v \) misses at most one vertex there, it is adjacent to an endpoint of this path. Joining the two paths by \( yv \) and this last edge gives a rainbow \( \li P{12} \).

If \( f \) lies in the component of order eleven, delete \( f \). The triangle gives a path of order three ending at \( y \). We show that a path of order nine starts at \( v \) in the remaining graph. If \( v \) misses at most one of the other ten vertices of the component, then they span at least
\[
    44-10=34
\]
edges. Thus they contain a \( \li P8 \) with an endpoint adjacent to \( v \). Otherwise \( v \) now has degree eight and misses two vertices. Delete \( v \) and one nonneighbor. The other nine vertices span at least
\[
    44-8-9=27
\]
edges and contain a \( \li P8 \). At least one endpoint is adjacent to \( v \). In either case \( yv \) joins the two paths to give a rainbow \( \li P{12} \). Cutting this path after four or six vertices gives \( \li P4\cup\li P8 \) or \( 2\li P6 \), respectively. This contradicts the choice of the coloring and completes the base step.

\subsection{Forcing two rainbow paths from a long path}
\label{ssec-vertex-deletion}

\begin{lemma}
    [Minimum degree forces a long path]
    \label{lem-min-deg-force-long-path}
    Suppose \( m \ge 3 \), \( n \ge 2m \). If every representative graph of a coloring of \( \li Kn \) has minimum degree at least \( m - 1 \), then there exists a representative graph containing a \( \li P{ 2m - 1 } \).
\end{lemma}
\begin{proof}
    Choose a representative graph \( G \) such that the order of a largest component is as large as possible. Suppose that each component has at most \( 2m - 2 \) vertices. If a component has a bridge, neither side of the bridge is a singleton since
    \[
        \delta(G) \ge m - 1 \ge 2.
    \]
    On each side choose a vertex other than the endpoint of the bridge. All its neighbors are on the same side. Thus each side has at least \( m \) vertices, a contradiction.

    Since \( n \ge 2m \), we may take an edge of \( \li Kn \) joining a largest component to another component. Delete the edge of \( G \) having its color and add the chosen edge. The deleted edge is not a bridge. Thus the new representative graph has a larger component, a contradiction.

    In a component of order at least \( 2m - 1 \), let \( \li v1 \cdots \li vj \) be a longest path. All neighbors of its endpoints lie on the path. If \( j \le 2m - 2 \), then
    \[
        \deg_G( \li v1 ) + \deg_G( \li vj ) \ge 2m - 2 > j - 1.
    \]
    Thus there exists \( 1 \le i \le j - 1 \) such that both \( \li v1\li v{i+1} \) and \( \li vi\li vj \) belong to \( G \). Indeed, the two sets of indices satisfying these conditions have total size greater than \( j - 1 \). Then
    \[
        \li v1 \cdots \li vi \li vj \cdots \li v{i+1} \li v1
    \]
    is a cycle on the vertices of the path. An edge joining this cycle to another vertex of the component gives a path on \( j + 1 \) vertices, a contradiction.
\end{proof}

\begin{lemma}
    [Long path splitting]
    \label{lem-long-path-splitting}
    Let \( a,b \ge 2 \), \( a + b = m \) and \( n \ge 2m \). Suppose every representative graph of a coloring of \( \li Kn \) has minimum degree at least \( m - 1 \). Then the coloring contains a rainbow \( \li P{2a} \cup \li P{2b} \).
\end{lemma}
\begin{proof}
    Interchanging \( a \) and \( b \) if necessary, let \( a \le b \). Suppose the coloring avoids a rainbow
    \[
        F = \li P{2a} \cup \li P{2b}.
    \]
    By Lemma~\ref{lem-min-deg-force-long-path}, there exists a representative graph \( G \) containing a path
    \[
        P = \li p1 \cdots \li p{2m-1}.
    \]
    We have
    \[
        \delta(G) \ge m - 1.
    \]
    There is no \( \li P{2m} \) in \( G \), since deleting its edge between the \( 2a \)-th and \( (2a+1) \)-st vertices gives \( F \).

    Let \( Q \) be a longest path in \( G - V(P) \), of order \( r \). Since \( n \ge 2m \), we have \( r \ge 1 \), counting a single vertex as a path. Since \( P \) contains a \( \li P{2b} \) disjoint from \( Q \), we have
    \[
        r < 2a \le m.
    \]

    Let \( x \) be either endpoint of \( Q \). Every neighbor of \( x \) outside \( P \) belongs to \( Q \). If \( x \) is adjacent to one of the first or last \( r \) vertices of \( P \), joining \( Q \) to the longer segment of \( P \) at that vertex gives a path on at least \( 2m \) vertices. If \( x \) is adjacent to two consecutive vertices of \( P \), inserting \( x \) between them gives a \( \li P{2m} \). Thus the neighbors of \( x \) on \( P \) occupy nonconsecutive positions from \( r+1 \) to \( 2m-r-1 \). There are \( 2(m-r)-1 \) positions in this interval. Hence
    \[
        m - 1 \le \deg_G(x) \le (r - 1) + (m - r) = m - 1.
    \]
    Equality implies that \( x \) is adjacent to all the other vertices of \( Q \) and to precisely the following vertices of \( P \),
    \[
        \li p{r+1},\ \li p{r+3},\ \ldots,\ \li p{2m-r-1}.
    \]
    Indeed, \( m-r \) nonconsecutive positions in the interval must start and end at its endpoints and have successive differences two. This holds for any choice of \( P \) and any longest path outside it.

    Suppose \( r=1 \). Then \( G - V(P) \) is independent and each of its vertices is adjacent to precisely the even positions on \( P \). Replace any odd-position vertex of \( P \) by an outside vertex. The displaced vertex has no neighbor among the remaining outside vertices. Thus the new outside set is independent. Applying the same argument to the displaced vertex, we see that it is adjacent to all even positions. Consequently all edges between the \( m-1 \) even positions and their complement belong to \( G \).

    Choose an edge \( uv \) of \( \li Kn \) inside this complement and delete the representative of its color. Starting with \( u,v \), we can use alternately the \( m-1 \) even positions and \( m-1 \) further vertices of the complement, since the complement has at least \( m+1 \) vertices. To avoid the deleted edge, first order the vertices from the complement. If the deleted edge joins the two sets, its endpoint in the complement is next to at most two places for even-position vertices. Since \( m-1 \ge 3 \), we can put its other endpoint elsewhere. This gives a rainbow \( \li P{2m} \), a contradiction.

    Suppose \( r \ge 2 \). If \( m-r \ge 2 \), join \( \li p{r+1} \) and \( \li p{r+3} \) to different endpoints of \( Q \). Replacing \( \li p{r+2} \) by \( Q \) gives a path of order
    \[
        2m-2+r \ge 2m,
    \]
    a contradiction. Thus
    \[
        r=m-1<2a\le m,\quad\text{which implies}\quad 2a=2b=m.
    \]
    Both endpoints of \( Q \) are adjacent to \( \li pm \) and to every other vertex of \( Q \). Since \( r \ge 3 \), joining the endpoints gives a cycle. Opening the cycle at any vertex makes it an endpoint of a longest path outside \( P \). Hence \( V(Q) \cup \pair{ \li pm } \) induces a clique.

    The two segments of \( P - \li pm \) each have \( m-1 \) vertices. Replace either segment by \( Q \), using its edge to \( \li pm \). The displaced segment is a longest path outside the new path, since an outside \( \li Pm \) would give two disjoint copies of \( \li Pm \). The same argument shows that each segment together with \( \li pm \) induces a clique.

    Choose an edge of \( \li Kn \) joining the first segment to \( Q \) and delete the representative of its color. At least one of the cliques on the first segment and on \( V(Q) \) remains complete. Take a Hamilton path in that clique ending at the chosen endpoint and append the chosen edge. This gives a path of order \( m \). The second segment together with \( \li pm \) still induces a clique with at most one edge missing, so it also contains a path of order \( m \). The two paths give a rainbow \( F \), a contradiction.
\end{proof}

\section{A path and an isolated edge}
\label{sec-isolated-edge}

\begin{theorem}
    \label{thm-ar-of-even-linear-forest-isolated}
    Let \( F \) be the disjoint union of even-order paths on \( 2m \) vertices containing at least one isolated edge. Then, for \( n \ge 2m \), 
    \[
        \ar( n, F ) = \ar( n, m\li P2 )
    \]
\end{theorem}

\noindent\textbf{Proof outline.}
For \( n=2m \) we use Ghalavand's argument. For \( n>2m \), we compare \( \li Lm(n) \) with \( \li Km \). Subsection~\ref{ssec-blocker} gives the upper bound \( \li Km \) when \( \li Lm(n)\le\li Km \) and covers the first order at which the matching value is \( \li Lm(n) \). For larger orders we use vertex deletion in Subsection~\ref{ssec-vertex-deltion-Dm}.
\begin{proof}
    If \( m=1 \), the two graphs are the same. Let \( m\ge2 \).
    According to the monotonicity of anti-Ramsey number, we have
    \[
        \ar( n, m\li P2 ) \le \ar( n, F )
        \le \ar( n, \li P{2m - 2} \cup \li P2 )
    \]
    It's sufficient to prove
    \[
        \ar( n, \li P{2m - 2} \cup \li P2 )
        \le \ar( n, m \li P2 )
    \]
    When \( m = 2 \), it's trivial. When \( m \ge 3 \), we discuss on whether \( n \) is the spanning case.
    \begin{itemize}
    \item \( n = 2m \). The reulst follows the result of Ghalavand~\cite{G}.
    We give the argument in Subsection~\ref{ssec-blocker}.
    \item \( n > 2m \). Recall from Equation~\ref{eq-two-exact-formulas} that for \( n > 2m \),
    \[
        \ar( n, m\li P2 )
        = \max\pair{ \li Km, \li Lm(n) }.
    \]
    Denote
    \[
        \li Dm := \li P{2m - 2} \cup \li P2,
    \]
    it's sufficient to prove 
    \[
        \ar( n, \li Dm ) \le \max\pair{ \li Km, \li Lm(n) }
    \]
    Considering the difference 
    \[
        \li Lm(n) - \li Km = (m - 2)(n - \ff{ 5m - 7, 2 })
    \]
    We discuss on \( n \) and the term
    \[
        \li Tm := \ff{ 5m - 7, 2 }.
    \]
    In this section, let \( \li n0 \) be the least \( n\ge2m \) with
    \[
        \ar( n,m\li P2 )=\li Lm(n).
    \]
    By~\eqref{eq-spanning} and the above difference,
    \[
        \li n0=2m \quad\text{if}\quad \li Lm(2m)\ge\li Km+1,
    \]
    and otherwise
    \[
        \li n0=\max\pair{2m+1,\ceil{\li Tm}}.
    \]
    \begin{itemize}
    \item \( 2m < n \le \li Tm \). We have
    \[
        2m+1 \le \ff{ 5m - 7, 2 },
    \]
    which implies
    \[
        m \ge 9,\qquad \text{and}\qquad \li Km \ge \li Lm(n).
    \]
    Since \( \li Km \) is irrelavant to \( n \), we cannot use the discussion on \( n \). To build the inequality
    \[
        \ar( n, \li Dm ) \le \li Km
    \]
    We prove it by contradiction, assume there exists a coloring to have at least
    \[
        \li Km + 1 = \dbinom{ 2m - 3 } 2 + 2
    \]
    colors avoiding rainbow \( \li Dm \).

    This case is closed through Subsection~\ref{ssec-blocker}.

    \item \( n > \li Tm \). We have
    \[
        \li Lm(n) > \li Km.
    \]
    It's sufficient to prove
    \[
        \ar( n, \li Dm ) \le \li Lm(n)
    \]
    If \( n=\li n0>2m \), the result follows from Subsection~\ref{ssec-blocker}. Otherwise \( n>\li n0 \). Suppose
    \[
        \ar( n-1,\li Dm )\le\li Lm(n-1).
    \]
    Use the same indution on \( n \) as Section~\ref{sec-no-isolated}, we prove it by contradiction, if
    \[
        \ar( n, \li Dm ) > \li Lm(n),
    \]
    then there exists a coloring with \( \li Lm(n) + 1 \) colors to avoid rainbow \( \li Dm \). Thus the deletion on arbitrary vertex \( v \) makes still a rainbow \( \li Dm \) avoid graph. Since the remaining colors are at most \( \li Lm(n-1) \), for every representative graph \( G \) we have
    \[
        \delta(G) \ge \li Lm(n) + 1 - \li Lm(n - 1) = m - 1.
    \]
    This case is closed in Subsection~\ref{ssec-vertex-deltion-Dm} by contructing a rainbow \( \li Dm \), which makes a contradiction.

    \end{itemize}

    \end{itemize}
\end{proof}

\subsection{A rainbow path and an isolated edge via matchings and blocks}
\label{ssec-blocker}

Recall that
\[
    \li Dm=\li P{2m-2}\cup\li P2,\qquad \li Tm=(5m-7)/2
\]
and \( \li n0 \) is the first order at which the matching value is \( \li Lm(n) \).

\noindent\textbf{The spanning case.}
We give the directed graph argument of Ghalavand~\cite[Theorem~3.1]{G} for \( n=2m \), \( m\ge3 \). Let a coloring of \( \li K{2m} \) use
\[
    q>\ar( 2m,m\li P2 )
\]
colors. Take a rainbow perfect matching and extend it to a representative graph \( G \). Write the matching edges as \( x_i y_i \), \( 1\le i\le m \). On the indices put an arc \( i\to j \) if \( i\ne j \) and \( y_i x_j\in E(G) \). Opposite arcs are allowed. Over all \( 2^m \) choices of the endpoint labels, each nonmatching edge gives an arc in exactly half the choices. Thus some choice gives at least
\[
    (q-m)/2
\]
arcs.

We show that a digraph on \( m \) vertices with no directed path of order \( m-1 \) has at most
\[
    \frac{\ar( 2m,m\li P2 )-m}{2}
\]
arcs. By Haas and Young~\cite{HY}, the integer parts of these bounds are \( 1,5,10 \) for \( m=3,4,5 \), respectively, and \( (m-2)^2 \) for \( m\ge6 \).

Let \( v_1\to\cdots\to v_r \) be a longest directed path, where \( r\le m-2 \). If \( r=1 \), there are no arcs. If \( r=2 \), each pair of opposite arcs forms an isolated component, and every remaining arc goes from a source to a sink. With \( t \) such pairs there are at most
\[
    2t+(m-2t)^2/4\le m^2/4
\]
arcs, which suffices since \( m\ge4 \).

Let \( r\ge3 \). Each outside vertex \( x \) sends no arc to \( v_1 \), receives none from \( v_r \) and, for each \( i<r \), admits at most one of \( v_i\to x \) and \( x\to v_{i+1} \). Otherwise we can extend the path. If the path vertices span a directed Hamilton cycle, no arc joins them to the outside, again by maximality. In this case the number of arcs is at most
\[
    r(r-1)+(m-r)(m-r-1)\le (m-2)^2,
\]
since
\[
    (r-2)(m-r-2)\ge0
\]
and \( m\ge5 \).

Otherwise at least \( r-1 \) arcs are missing among the path vertices. Indeed, each missing arc excludes \( (r-2)! \) of the \( (r-1)! \) cyclic orders. Thus the total number of arcs is at most
\[
\begin{aligned}
    &(r-1)^2+(m-r)(r-1)+(m-r)(m-r-1)\\
    &\qquad=(m-2)^2+1-(r-2)(m-r-2).
\end{aligned}
\]
This suffices unless \( r=m-2\ge4 \) and equality holds. Then the two outside vertices are joined in both directions, and exactly \( r-1 \) arcs are missing among the path vertices.

No two missing arcs occur in a common cyclic order. Thus each pair has a common tail, has a common head or consists of opposite arcs, since two disjoint arcs or two consecutive arcs can be completed to a cycle. An opposite pair is impossible since no third arc is incompatible with both. Hence all missing arcs have a common tail or all have a common head. The other \( r-1 \) vertices induce all possible arcs. Any arc between these vertices and the outside, together with an arc on the outside pair and a suitable ordering of the \( r-1 \) vertices, gives a directed path of order \( r+1 \). So the two outside vertices have at most four arcs to or from the path, contrary to equality, which requires
\[
    2(r-1)>4.
\]

Our choice of endpoint labels therefore gives a directed path \( i_1\to\cdots\to i_{m-1} \). In \( G \), the path
\[
    x_{i_1}y_{i_1}\cdots x_{i_{m-1}}y_{i_{m-1}}
\]
and the unused matching edge form a rainbow \( \li Dm \). This proves
\[
    \ar( 2m,\li Dm )\le\ar( 2m,m\li P2 ).
\]

\noindent\textbf{The nonspanning case.}
Suppose now that \( 2m<n\le\li n0 \). We prove
\[
    \ar( n,\li Dm )\le\max\pair{ \li Km,\li Lm(n) }.
\]
Since
\[
    \li Lm(2m)-\li Km=(m-2)(7-m)/2,
\]
the spanning matching formula gives
\[
    \li n0=2m
\]
if this difference is at least one. Otherwise \( m\ge7 \) and
\[
    \li n0=\max\pair{2m+1,\ceil{\li Tm}}.
\]
Thus
\begin{equation}\label{eq-host-range}
    4\le n-(2m-3)\le\max\pair{4,\ceil{(m-1)/2}}\le(m+1)/2.
\end{equation}
In particular
\[
    n\le(8m-11)/3.
\]
This includes \( (m,n)=(7,15),(8,17) \). Suppose that a coloring of \( \li Kn \) with
\[
    q>\ar( n,m\li P2 )
\]
colors avoids rainbow \( \li Dm \). Then
\begin{equation}\label{eq-colors-iso}
    q\ge\dbinom{2m-3}2+2+\max\pair{0,(m-2)(n-\li Tm)}.
\end{equation}

We first observe that for any fixed set of \( 2m-3 \) vertices, there are two disjoint edges of different colors, one outside this set and one joining it to the outside. Indeed, at least two colors occur on the edges meeting the outside. Form a bipartite graph on the two classes of edges, joining disjoint edges. Any two crossing edges have a common neighbor since there are at least four outside vertices. Every outside edge has a crossing neighbor. The graph is connected, so some adjacent pair has different colors.

If after removing these two colors a rainbow graph on the fixed set misses at most \( 2m-6 \) edges, the degree sum at any nonedge is at least \( 2m-3 \), since only that nonedge is counted twice among the missing edges. By Ore's theorem~\cite{Ore} there is a Hamilton cycle. Open it at the endpoint of the crossing edge and prepend this edge. The resulting \( \li P{2m-2} \) and the outside edge give a rainbow \( \li Dm \).

\medskip
\noindent\textbf{Existence of a connected representative.}
Suppose there is none. By the partition formula~\eqref{reserveeven:eq:intersection}, we have a partition into \( t\ge2 \) parts with \( r\le t-1 \) crossing colors. All remaining colors are represented once within the parts, giving a connected graph on each part. We use the partition argument of Yuan~\cite[Definition~8 and Lemma~9]{Yuan2021}.

Let \( b \) be the order of a largest part and
\[
    w=n-b.
\]
Let \( e_1 \) be the number of chosen edges in this part and \( e_2 \) the total number in the other parts. Then
\begin{equation}\label{eq-parts}
    q=e_1+e_2+r,\quad 1\le r\le t-1\le w,\quad e_2+r\le\dbinom w2+1.
\end{equation}
Indeed, merging two outside parts increases the sum of the binomial coefficients by at least one. We claim that
\[
    b>2n/3.
\]
Otherwise, move vertices from smaller parts to larger ones until a part reaches \( \floor{2n/3} \), then merge the remaining parts. Each move increases the sum by at least one, compensating for the loss of a part if a singleton disappears. Since \( \floor{2n/3}\ge n/2 \), we have
\[
    q\le\dbinom{2n/3}2+\dbinom{n/3}2+1
    =5n^2/18-n/2+1<\dbinom{2m-3}2+2.
\]
Here we use
\[
    \dbinom x2=x(x-1)/2
\]
for real \( x \). The quadratic increases with \( n \), so the gap is at least
\[
    (2m^2-19m+116)/81>0
\]
by \( n\le(8m-11)/3 \), contrary to~\eqref{eq-colors-iso}.

Let \( p,u \) be the orders of longest paths in the chosen graphs on the largest part and its complement, respectively. Counting a singleton as a path, by the Erd\H os--Gallai path bound~\cite[Theorem~1.1]{FKLV},
\[
    p\ge1+2e_1/b,\qquad u\ge1+2e_2/w.
\]
Joining their endpoints by a crossing edge gives a rainbow path since the crossing colors were excluded. Thus
\[
    p+u\le2m-1.
\]

\noindent\textbf{If \( b\le2m-3 \).}
Put
\[
    a=2m-3-b \qquad \text{and}\qquad \tau=\dbinom b2-e_1.
\]
By~\eqref{eq-colors-iso} and~\eqref{eq-parts},
\[
    e_2\ge ab+\dbinom a2+\tau+2-r.
\]
Thus
\begin{align*}
 p+u&\ge 2m-2+a(2b/w-1)+2\tau(1/w-1/b)\\
 &\qquad+2\left(\dbinom a2+2-r\right)/w.
\end{align*}
Since \( b>2w \) and \( r\le w \), if \( a\ge1 \), the excess over \( 2m-2 \) is greater than
\[
    3a-2\ge1,
\]
a contradiction.

Let \( b=2m-3 \). If the chosen graph on this part has no Hamilton path, then
\[
    \tau\ge b-1.
\]
Indeed, with at most \( b-2 \) missing edges, the degree sum at any nonedge is at least \( b-1 \). Adjoining a universal vertex and applying Ore's theorem gives a Hamilton cycle and hence the required path. Now
\[
    w=n-(2m-3)\le(m+1)/2,\qquad \text{so}\qquad 3w\le 2m-2.
\]
Hence
\[
 p+u\ge 2m-2+\frac{4m-4}{w}-4+\frac{2}{2m-3}>2m-1,
\]
a contradiction.

Fix a Hamilton path in this part. If \( e_2>0 \), keep one chosen outside edge and join a third outside vertex to an endpoint of the path. This gives a rainbow \( \li Dm \). If \( e_2=0 \), choose a crossing edge and a disjoint outside edge of different colors as above. Since \( e_1=q-r \), at most \( r-2 \) edges are missing in the part. Removing both colors leaves at most
\[
    r\le w\le2m-6
\]
missing edges. The preceding Hamilton cycle argument gives a rainbow \( \li Dm \).

\noindent\textbf{If \( b\ge2m-2 \).}
Suppose \( p\ge2m-2 \). Take a path of order \( 2m-2 \) in this part. If \( b>2m-2 \), join a spare vertex to any outside vertex. If \( b=2m-2 \), then \( w\ge3 \). Keep a chosen outside edge if \( e_2>0 \). Otherwise all outside parts are singletons by connectivity, so any edge between them has a crossing color. In each case we get a rainbow \( \li Dm \).

Thus \( p\le2m-3 \). If \( p\le3 \), then
\[
    e_1\le b.
\]
By \( w\le n-2m+2 \),
\[
    q\le n+\dbinom{n-2m+2}2+1<\dbinom{2m-3}2+2,
\]
where \( n\le(8m-11)/3 \) gives a gap of at least
\[
    (16m^2-74m+76)/9>0.
\]
Thus \( p\ge4 \). Put
\[
    j=2m-3-p.
\]
Since \( u\le j+2 \), we have
\[
    e_2+r\le(j+3)w/2.
\]

The connected graph on the largest part has no \( \li P{p+1} \), with \( b\ge p+1\ge5 \). The connected path bound of Kopylov and independently Balister, Gy\H ori, Lehel and Schelp~\cite{Kop,BGLS} gives
\[
 e_1\le\max\pair{h(b,p,1),h(b,p,\floor{(p-1)/2})},\qquad
 h(b,p,z)=\dbinom{p-z}2+z(b-p+z).
\]
For the first term,
\[
    q\le\dbinom{p-1}2+n-p+1+(j+1)w/2.
\]
Since \( p\ge4 \), \( w\le n-2m+2 \) and \( 3n\le8m-11 \),
\[
    2m+p-5-w\ge4m-3-n\ge2(n-2m+4).
\]
Thus
\begin{align*}
 \dbinom{2m-3}2-\dbinom{p-1}2-(j+1)w/2
 &=(j+1)(2m+p-5-w)/2\\
 &\ge(j+1)(n-2m+4)\ge n-p.
\end{align*}
It follows that
\[
    q\le\li Km.
\]

For the second term let
\[
    z=\floor{(p-1)/2}.
\]
Then
\[
 h(b,p,z)=zb-\dbinom{z+1}2+\dbinom{p-2z}2\le(m-2)b-\dbinom{m-1}2.
\]
Indeed, \( \binom{p-2z}2 \) is zero for odd \( p \) and one for even \( p \). Increasing \( z \) by one increases
\[
    zb-\dbinom{z+1}2
\]
by \( b-z-1 \), and \( z\le m-2 \), with \( z\le m-3 \) for even \( p \). Since
\[
    (j+3)/2\le m-2,
\]
adding the outside edges gives
\[
    q\le\li Lm(n)-1.
\]
Both bounds contradict~\eqref{eq-colors-iso}. Thus a connected representative graph exists.

\medskip
\noindent\textbf{The block containing a longest cycle.}
Let \( G \) be a connected representative graph. There is no \( \li P{2m} \) in \( G \). If \( G \) contains a cycle of order \( 2m-2 \) or \( 2m-1 \), take a host edge between two outside vertices. In the first case delete the edge of its color on the cycle, and in the second case delete an endpoint of the edge of its color. If this color does not occur, delete any edge or any vertex, respectively. In either case the path and the outside edge give a rainbow \( \li Dm \).

Since \( q>n-1 \), there is a cycle. Let \( c \) be the order of a longest cycle and let \( b,e \) be the numbers of vertices and edges in the maximal \( 2 \)-connected block containing it. Put
\[
    \ell=2m-3-c.
\]
We have
\begin{equation}\label{eq-longest-block}
 c\le2m-3,\qquad 2q\le c(n-1),\qquad q-e\le(\ell+2)(n-b).
\end{equation}
The second inequality follows from the Erd\H os--Gallai circumference bound~\cite[Theorem~1.2]{FKLV}. For the last inequality, each component outside the block has exactly one attachment vertex in it. Otherwise a path between two attachment vertices through the component enlarges the block. Run a depth-first search on the component together with this vertex, rooted at the attachment vertex. From a vertex of depth \( u \), follow the tree path to the root and a shortest path in the block to the cycle. Going round the cycle from this first contact gives a path on at least \( u+c \) vertices. Thus
\[
    u+c\le2m-1,\qquad \text{so}\qquad u\le\ell+2.
\]
Each edge of the search graph joins an ancestor to a descendant. Counting it at its deeper endpoint gives at most \( \ell+2 \) edges per outside vertex. Summing over the components proves~\eqref{eq-longest-block}.

By~\eqref{eq-colors-iso},
\begin{align*}
 2q-\frac{3(2m-3)}4(n-1)
 &\ge(2m-3)(2m-4)+4-\frac{3(2m-3)}4(n-1)\\
 &\qquad +2\max\pair{0,(m-2)(n-\li Tm)}.
\end{align*}
The right side decreases up to \( n=\li Tm \) and then increases with slope
\[
    (2m-7)/4>0.
\]
Its minimum is
\[
    (2m^2-13m+47)/8>0.
\]
Thus
\[
    c>3(2m-3)/4\qquad \text{and}\qquad 0\le\ell<(2m-3)/4.
\]

\noindent\textbf{If \( b>c \).}
The block is \( 2 \)-connected, has order \( b\ge c+1\ge5 \) and contains no cycle of order at least \( c+1 \). Kopylov's theorem~\cite[Theorem~1.3]{FKLV} gives
\[
    e\le\max\pair{h(b,c+1,2),h(b,c+1,\floor{c/2})}.
\]
For the first term, by~\eqref{eq-longest-block},
\begin{align*}
 q &\le\dbinom{c-1}2+2(b-c+1)+(\ell+2)(n-b)\\
   &=\dbinom{c-1}2+2(n-2m+4)+\ell(n-b+2).
\end{align*}
Since
\[
    n-b\le n-2m+2+\ell,
\]
the difference between \( \binom{2m-3}2 \) and the last expression is at least
\[
 g(\ell)=(\ell+1)(2m-4-\ell/2)-2(n-2m+4)-\ell(n-2m+4+\ell).
\]
This is concave in \( \ell \). By~\eqref{eq-host-range},
\[
 g(0)\ge m-7\ge0,\qquad
 g\left(\frac{2m-3}4\right)\ge\frac{12m^2-64m-107}{32}\ge0.
\]
Thus
\[
    q\le\dbinom{2m-3}2.
\]

For the other term let
\[
    z=\floor{c/2}.
\]
We have
\[
    z\le m-2,\quad \dbinom{c+1-2z}2\le1\quad \text{and}\quad
    \ell+2\le(2m-3)/4+2\le m-2.
\]
Since \( b>m-2 \), the same comparison as for the connected path bound gives
\[
 q\le zb-\dbinom{z+1}2+1+(\ell+2)(n-b)\le\li Lm(n).
\]
Both inequalities contradict~\eqref{eq-colors-iso}.

\noindent\textbf{If \( b=c<2m-3 \).}
By \( e\le\binom c2 \) and~\eqref{eq-longest-block},
\[
 q-\dbinom{2m-3}2\le f(\ell):=(\ell+2)(n-2m+3+\ell)-\ell(4m-7-\ell)/2.
\]
Since \( f \) is convex on \( [1,(2m-3)/4] \), it suffices to compare its endpoint values with
\[
    2+\max\pair{0,(m-2)(n-\li Tm)}
\]
in~\eqref{eq-colors-iso}. For either endpoint, \( f(\ell) \) minus this quantity increases up to \( \li Tm \) and is nonincreasing thereafter since \( \ell+2\le m-2 \). Hence it suffices to take
\[
    n=\max\pair{2m+1,\li Tm},
\]
allowing real \( n \).

If \( \li Tm\ge2m+1 \), then \( m\ge9 \). At \( n=\li Tm \),
\[
 f(1)=(11-m)/2\le1,\qquad
 f\left(\frac{2m-3}4\right)=\frac{-12m^2+112m-125}{32}\le1,
\]
whereas the required excess is two. If \( \li Tm<2m+1 \), then \( m=7,8 \). At \( n=2m+1 \), the required excess minus the two endpoint values is, respectively,
\[
    \frac{17-(2m-15)^2}{8}>0,\qquad
    \frac{4m^2+12m-279}{32}>0.
\]
In either case we have a contradiction.

\noindent\textbf{If \( b=c=2m-3 \).}
By~\eqref{eq-longest-block}, at most
\[
    2(n-2m+3)
\]
edges of \( G \) lie outside the block. By~\eqref{eq-colors-iso}, at most
\[
    2(n-2m+3)-2
\]
edges are missing inside it. Choose the two disjoint edges of different colors as at the beginning of the nonspanning case. Removing their colors from the block leaves at most
\[
    2(n-2m+3)\le m+1\le2m-6
\]
missing edges. The Hamilton cycle argument gives a rainbow \( \li Dm \), a contradiction.

Thus
\[
    \ar( n,\li Dm )\le\ar( n,m\li P2 )
\]
for \( 2m\le n\le\li n0 \). In particular, since \( m\li P2\subseteq\li Dm \),
\[
    \ar( \li n0,\li Dm )=\ar( \li n0,m\li P2 )=\li Lm(\li n0).
\]

\subsection{A rainbow path and an isolated edge from a long path}
\label{ssec-vertex-deltion-Dm}

\begin{lemma}
    Suppose \( m \ge 3 \), \( n > 2m \). If every representative graph \( G \) of a coloring of \( \li Kn \) satisfies
    \[
        \delta(G) \ge m - 1,
    \]
    then the coloring contains a rainbow
    \[
        \li Dm := \li P{ 2m - 2 } \cup \li P2
    \]
\end{lemma}
\begin{proof}
    According to the Lemma~\ref{lem-min-deg-force-long-path}, we have a path
    \[
        Q=\li v1\cdots\li v{2m-1}
    \]
    in some representative graph \( G \). Suppose there is no rainbow \( \li Dm \). If \( G-V(Q) \) has an edge, this edge together with \( \li v2\cdots\li v{2m-1} \) makes a rainbow \( \li Dm \). As a result, all the edges on \( G \) must be adjacent to \( Q \), which also means all the edges are belonging to a same connected component. \( G - V(Q) \) is independent.

    Since
    \[
        \deg(x) \ge m - 1,
    \]
    choose \( x \in V(G) \backslash V(Q) \), we know that \( x \) cannot connect any one of the two endpoints of \( Q \); otherwise we get a longer path \( \li P{2m} \), which contains \( \li Dm \). Nor can \( x \) be adjacent to two consecutive vertices of \( Q \), since inserting it gives the same longer path. Thus \( x \) must be connected to
    \[
        \li v2, \li v4, ..., \li v{ 2m - 2 }
    \]
    to achieve the degree. 
    
    Since \( n > 2m \), there are at least two vertices outside \( Q \). Choose \( y \) outside \( Q \) distinct from \( x \) and consider the edge \( \li v1 y \in E(\li Kn) \), and reserve it. If its color does not occur on \( \li v2\cdots\li v{2m-1} \), we already have a rainbow \( \li Dm \). Otherwise replace the odd-indexed endpoint of the edge of this color on that path by \( x \). For an internal vertex \( \li v{2i+1} \), use \( \li v{2i}x\li v{2i+2} \), and for \( \li v{2m-1} \), use \( \li v{2m-2}x \). The new edges are in \( G \) but not on \( Q \), so their colors are distinct and absent from \( Q \). The new \( \li P{2m-2} \) and \( \li v1 y \) make a rainbow \( \li Dm \), a contradiction.
\end{proof}

\appendix
\section{Anti-Ramsey number of even path}
\label{app-even-path}

We give the even-order case of Yuan's theorem~\cite[Theorem~1]{Yuan2021}. We use his representative graph argument. We give a separate argument for equality in the stability bound.

\begin{theorem}[Yuan]
For \( n\ge 2m\ge6 \), we have
\[
    \ar( n,\li P{2m} )=\max\pair{ \li Cm,\li Lm(n)+1 }.
\]
\end{theorem}
\begin{proof}
Lemma~\ref{lem-clique-lower-bound-of-no-isolated} gives the first lower bound. Color the edges meeting a fixed set of \( m-2 \) vertices distinctly and use two new colors on the remaining edges. A \( \li P{2m} \) has at least
\[
    2m-1-2(m-2)=3
\]
edges outside the fixed set, which gives the other lower bound.

Suppose a coloring with more than \( \max\pair{ \li Cm,\li Lm(n)+1 } \) colors avoids a rainbow \( \li P{2m} \). By merging colors we may assume that the number of colors is
\[
    q=\max\pair{ \li Cm+1,\li Lm(n)+2 }.
\]
We first consider \( 2m\le n\le\floor{(5m-1)/2} \) for \( m\ge4 \), and \( n=6 \) for \( m=3 \). In particular
\[
    n-(2m-2)\le(m+3)/2.
\]

\medskip
\noindent\textbf{Two configurations.}
First, suppose a representative graph contains \( 2m-2 \) vertices missing at most \( 2m-6 \) edges among them. The number of colors exceeds the number of host edges inside this set by at least two, since
\[
    q\ge\dbinom{2m-2}2+2.
\]
Thus at least two colors are absent from all these edges. Each occurs on a host edge with an endpoint outside. Form a bipartite graph on the outside edges and the crossing edges of the host, with adjacency meaning incidence. It is connected since any two crossing edges have a common outside neighbor and each outside edge meets a crossing edge. On a walk from an edge of one absent color to an edge of the other, take the first change of color. The two incident edges form a path \( xyz \) with \( x,y \) outside and \( z \) inside. Their colors differ and one is absent inside. Deleting both colors from the representative graph inside therefore removes at most one edge, leaving at most \( 2m-5 \) missing edges. Thus the degree sum at each nonedge is at least \( 2m-2 \), and Ore's theorem~\cite{Ore} gives a Hamilton cycle. Open it at \( z \) and prepend \( xy,yz \), a contradiction.

Second, suppose a representative graph contains a bipartite graph with parts \( X,Y \) of sizes \( m-1,m+1 \), missing at most \( m-3 \) crossing edges. Choose \( y\in Y \) adjacent to all of \( X \) and \( y'\in Y\setminus\{y\} \). The remaining balanced bipartite graph has a Hamilton cycle. Indeed, in a balanced graph with parts of size \( t\ge2 \) missing at most \( t-2 \) edges, the degree sum at a missing pair across the parts is at least \( t+1 \). If adding such a pair first gives a Hamilton cycle, deleting it gives a Hamilton path \( x_1y_1\cdots x_ty_t \). For some \( i \) both \( x_1y_i \) and \( x_i y_t \) are present, giving a Hamilton cycle already. This proves the assertion by adding missing pairs. Now if the color of \( yy' \) occurs on the cycle, open it at that edge, starting at its endpoint in \( X \). Otherwise open it at any \( x\in X \) for which \( yx \) has color different from \( yy' \). In both cases prepending \( y',y \) gives a rainbow \( \li P{2m} \).

\medskip
\noindent\textbf{A connected representative graph.}
Suppose no representative graph is connected. By~\eqref{reserveeven:eq:intersection}, we have a partition into at least two parts with at most the number of parts minus two crossing colors. The other colors are represented inside the parts, giving a connected graph on each part. Let \( p \) be the largest order of a path in these graphs. If \( p<m \), then by the Erd\H os--Gallai path bound~\cite[Theorem~1.1]{FKLV}, on each part of order \( v \) the number of edges plus one is at most \( (m-1)v/2 \), also for \( v=1 \). Thus
\[
    q\le(m-1)n/2-2<\li Lm(n)+2.
\]

Let a part of order \( b \) contain such a path of order \( p\ge m \). Since a crossing edge can join it to any path in another part, \( p\le2m-2 \). Put
\[
    j=2m-2-p.
\]
Each other part has longest path of order at most \( j+1 \). If \( j=0 \), all other parts are singletons. For \( b=p \) the chosen part misses at most
\[
    n-b-3\le2m-6
\]
edges, contrary to the first configuration above. For \( b>p \), the connected path bound~\cite{BGLS,Kop} gives
\[
 q\le\max\pair{ \dbinom{p-1}{2}+b-p+1,\ (m-2)b-\dbinom{m-1}{2}+1 }+n-b-1.
\]
The two terms after addition are at most \( \li Cm \) and \( \li Lm(n) \), respectively.

Suppose \( 1\le j\le m-2 \). By the same path bound of Erd\H os and Gallai, the number of edges in each other part of order \( v \), plus one, is at most \( (j+1)v/2 \). Hence the total contribution outside the chosen part, including crossing colors, is at most
\[
    (j+1)(n-b)/2-1.
\]
For \( b>p \), the connected path bound gives at most the larger of
\[
 \dbinom{p-1}{2}+b-p+1,\qquad
 zb-\dbinom{z+1}{2}+\mathbf{1}_{\{p\ {\rm even}\}},\qquad z=\floor{(p-1)/2}.
\]
When \( p=3 \) and \( b>p \), the graph is a star, so the bound \( b-1 \) holds directly. Indeed a vertex off a longest three-vertex path can attach only at its middle vertex, and no edge can join two leaves without giving a longer path. The second term is at most
\[
    (m-2)b-\dbinom{m-1}{2}+1,
\]
giving
\[
    q\le\li Lm(n).
\]
The first is at most
\[
    \dbinom p2+b-p,
\]
also a bound when \( b=p \). Since \( (j+1)/2\ge1 \),
\[
 q\le\dbinom{2m-2-j}{2}+\frac{j+1}{2}\left(\frac{m+3}{2}+j\right)-1\le\li Cm .
\]
Indeed \( \li Cm \) minus the middle expression is concave in \( j \) and has values
\[
    (3m-7)/2 \quad\text{and}\quad (m-1)(3m-11)/4+2
\]
at the endpoints. This proves the existence of a connected representative graph.

\medskip
\noindent\textbf{The case \( m=3,\ n=6 \).}
The connected representative graph has eight edges. Add edges as long as there is no Hamilton path. For a nonadjacent pair of largest degree sum in the resulting graph, this sum is at most four. Indeed adding the pair produces a Hamilton path, so after adjoining a universal vertex we have a spanning path between the pair. A degree sum of at least seven in the enlarged graph would close this path to a Hamilton cycle by the index argument in Lemma~\ref{lem-min-deg-force-long-path}. If one endpoint has degree one in the maximal six-vertex graph, all nonneighbors of the other endpoint have degree one, giving at least two leaves. The remaining four vertices then induce a clique in the representative graph, already excluded. Otherwise both degrees are two, so the union of their nonneighbor sets gives at least four vertices of degree at most two. In the representative graph those four span at most one edge, by counting the eight edges. If they are independent, at least seven of the eight crossing edges to the remaining vertices \( a,b \) are present. Write the four as \( x,y,z,w \), with any missing crossing edge incident with \( x \). Use the host edge \( xy \) followed by \( y,a,z,b,w \), interchanging \( a,b \) or \( z,w \), or both, as needed. Each crossing edge incident with \( y,z,w \) is omitted by some such order. Thus one order avoids the color of \( xy \), giving a rainbow Hamilton path. If they span an edge, each has degree two, and the two not incident with this edge see both remaining vertices. Starting with the edge, one can thus continue alternately through the other four vertices, a contradiction.

\medskip
\noindent\textbf{The stability bound.}
Let \( m\ge4 \) and let \( G \) be any connected representative graph. Adjoin a universal vertex. The resulting graph is \( 2 \)-connected and has no cycle of order at least \( 2m+1 \). For a graph of order \( N\ge2m+1 \) with these properties, the stability theorem of F\"uredi, Kostochka, Luo and Verstra\"ete~\cite[Theorem~2.3]{FKLV} applies when the number of edges exceeds
\[
 \max_{i\in\{3,m-1\}} \left\{ \dbinom{2m+1-i}{2}+i(N-2m-1+i) \right\}.
\]
In this case either all edges meet a set of \( m \) vertices, or all but \( 2m-1 \) vertices are independent with neighbors confined to two prescribed vertices among the \( 2m-1 \). In the first case, by~\cite[Lemma~4.6]{FKLV}, there is a \( K_{m,m+1} \) missing at most \( m-3 \) edges. If the universal vertex belongs to its smaller part, this gives the second configuration above in \( G \). Otherwise \( G \) contains a balanced bipartite graph with parts of size \( m \) missing at most \( m-3 \) edges, hence a Hamilton cycle on these \( 2m \) vertices by the same argument. In the other case the universal vertex must be one of the two prescribed vertices, so \( G \) has at least \( n-2m+2 \) leaves. Set aside that many leaves. The remaining \( 2m-2 \) vertices miss at most
\[
    n-2m\le2m-6
\]
edges, also impossible.

Here for \( N=n+1 \) the two terms in the maximum, minus \( n \), are
\[
 \dbinom{2m-2}{2}+2n-6m+9,\qquad \li Lm(n)+2.
\]
The first is smaller than \( \li Cm+1 \) for \( n<\floor{(5m-1)/2} \). For \( n\ge(5m-3)/2 \) the second minus the first is
\[
    (m-4)(n-2m-(m-5)/2),
\]
allowing equality when \( m=4 \). Consequently only \( q=\li Lm(n)+2 \) with \( n\ge(5m-3)/2 \) remains.

\medskip
\noindent\textbf{Equality.}
If an edge of \( G \) lies in at most \( m-4 \) triangles, contract it. The resulting connected graph has no \( \li P{2m} \), since any such path lifts through the contracted edge. It has at least
\[
    q-(m-3)>\li Lm(n-1)+2
\]
edges. Since \( n-1\ge2m+(m-5)/2 \) and \( n-1\ge2m \), adjoining a universal vertex again gives strict inequality in the stability bound. In the first case above, the almost complete \( K_{m,m+1} \) also exists before contraction by~\cite[Lemma~3.1]{FKLV}, applied to the two augmented graphs. This was excluded. Hence the contracted graph has at least
\[
    n-2m+1\ge2
\]
leaves. Some leaf was not the contracted vertex, so in \( G \) it has degree at most two, and at most one when \( m=4 \) since then the contracted edge lies in no triangle.

Contract instead an edge incident with this vertex of degree at most two. It too lies in at most \( m-4 \) triangles, so again we obtain the second case. Set aside \( n-2m+1 \) leaves. The other \( 2m-2 \) vertices miss at most \( n-2m+1 \) edges, since at most two edges were lost by contraction. Returning to \( G \), we lose at most one further edge among these vertices by keeping the other endpoint of the contracted edge. For \( m\ge5 \),
\[
    n-2m+2\le2m-6.
\]
For \( m=4 \) the vertex had degree one, so no further edge is lost and
\[
    n-2m+1\le2.
\]
Both cases give the first forbidden configuration.

Thus every edge in every connected representative graph lies in at least \( m-3 \) triangles. This holds for nonadjacent pairs as a bound on their common neighbors too. Indeed, insert the pair and delete the edge of its color. The deleted edge was in a triangle, so the new representative graph is connected. Every common neighbor of the pair in this graph was a common neighbor before the change.

Put \( r=m-2 \). We show that
\[
    \delta(G)\ge r+1.
\]
Otherwise there is a vertex \( x \) of degree \( r \). Its neighbors form a clique \( X \), and every vertex in \( Y=V(G)\setminus X \) misses at most one vertex of \( X \). Call a vertex of \( Y \) full if it sees all of \( X \). Write
\[
    u=\abs{Y}\ge r+5 \quad\text{and}\quad e=e(G[Y]).
\]
As \( q=\li Lm(n)+2 \),
\[
 e=3+\abs{\pair{ y\in Y:y\text{ is not full} }}.
\]
In particular, \( x \) is full and isolated in \( G[Y] \).

We use the following observation. Suppose we have \( r+1 \) disjoint paths on a total of \( r+4 \) vertices of \( Y \), allowing singletons. All path edges and the available edges to \( X \) are jointly rainbow. Each path endpoint misses at most one vertex of \( X \). Order and orient the paths. Each gap between successive paths can be filled by at least \( r-2 \) vertices of \( X \). If one gap admits all \( r \) vertices, we can fill the gaps distinctly by Hall's theorem provided another gap admits at least \( r-1 \) vertices. The same holds if two gaps each admit at least \( r-1 \) vertices and their union is \( X \). Indeed, every set of \( r-1 \) gaps includes one of these two gaps, and smaller sets satisfy Hall's condition immediately. The result is a rainbow path of order
\[
    2r+4=2m.
\]
In particular, we can place the singleton \( x \) between two paths with facing endpoints whose neighborhoods together cover \( X \).

Suppose \( G[Y] \) contains a \( \li P4 \). Use this path and add singletons including \( x \). Unless we are done, all vertices of \( Y \) except \( x \) and the two internal vertices of the path miss the same vertex \( a\in X \). Indeed we can choose any other singleton and either endpoint to face \( x \). Thus \( e\ge u \). If an internal vertex \( y \) sees \( a \), deleting \( y \) leaves at least two edges as \( x \) is isolated. Choose two of them including the surviving edge of the original path. If disjoint, join \( y \) to its neighbor on the surviving edge. If incident, join \( y \) to one of its two original neighbors other than their common endpoint. This gives three edges forming one or two paths with \( y \) an endpoint. Complete with singletons including \( x \). We can ensure an endpoint missing \( a \) on a path other than the ones containing \( x,y \). Indeed only one other vertex besides \( x,y \) could see \( a \), so a second nonsingleton has such an endpoint. If there is no second nonsingleton, choose a singleton missing \( a \), possible since \( u\ge7 \). Placing \( x \) between this endpoint and \( y \) gives the contradiction.

Hence all vertices of \( Y \) except \( x \) miss \( a \), and \( G[Y]-x \) has \( u+2 \) edges. It contains a linear forest of four edges on at most \( r+3 \) vertices. For \( r=2 \) it has six vertices and nine edges, so it contains a \( \li P5 \) by the connected path bound (a disconnected graph on six vertices without a \( \li P5 \) has at most seven edges, by applying the same bound to a component of order five or counting pairs in components of order at most four). For \( r\ge3 \), take the original \( \li P4 \). A disjoint edge, an extension at either end, or distinct outside neighbors of the two internal vertices give the required forest, in the last case two disjoint \( \li P3 \)'s. Otherwise at most
\[
    6+(u-5)<u+2
\]
edges are possible. Add singletons to this forest to get \( r-1 \) paths on \( r+3 \) vertices. Starting with \( a,x \), alternate the vertices of \( X\setminus\{a\} \) with these paths, a contradiction.

Thus the components of \( G[Y] \) are stars, triangles and singletons. If the edges form a matching, at most \( e-3 \) edges have a nonfull endpoint. Put three edges with full endpoints consecutively and add \( r-2 \) singletons. Two gaps admit all of \( X \), giving the contradiction. If two incident edges and a disjoint edge exist, use them and add singletons including \( x \). Their four endpoints must miss the same vertex of \( X \), or we are done. For \( r=2 \) this gives
\[
    e\ge7>u-1=6.
\]
For \( r\ge3 \) every other vertex except \( x \) and the common endpoint must miss that vertex too, giving
\[
    e\ge u+1.
\]
Both contradict \( e\le u-1 \).

It remains that the edges form a star or triangle. For \( e=3 \), all vertices are full. Choose \( y\ne x \) isolated in \( G[Y] \). For \( e\ge4 \), we have a star and \( e\le u-2 \), hence at least five full vertices. Choose a full \( y\ne x \) other than the center. Use the host edge \( xy \) and discard its color in \( G \). Choose a two-edge path disjoint from \( x,y \) in the star or triangle. If the discarded edge joined \( X \) to a nonfull vertex, avoid using that vertex as an endpoint or singleton. This is possible since a star with at least four edges loses at most one leaf to \( y \) and at most one to the discarded color. Add singletons to obtain \( r+1 \) paths on \( r+4 \) vertices. We can ensure an available full endpoint outside \( xy \), since at most one further vertex is internal and at most one has lost an edge to \( X \). Orient that endpoint toward an endpoint of \( xy \) still full, placing \( xy \) internally in the order. One gap admits all of \( X \). If both \( x,y \) remain full, the other gap at \( xy \) admits at least \( r-1 \) vertices, as required. If one endpoint of \( xy \) has lost an edge to \( X \), choose a full endpoint of the two-edge path and a full singleton to face the two ends of \( xy \). For a triangle this is immediate. In the star at least three leaves were full since only \( e-3 \) vertices were not full. One can take a full leaf other than \( y \) and leave a further full leaf as a singleton if the star has at least four edges. For a three-edge star all vertices were full. The two gaps now satisfy the observation. This proves
\[
    \delta(G)\ge m-1.
\]

\medskip
\noindent\textbf{Finishing the proof.}
In the equality case \( n>2m \). The connected graph \( G \) contains a path of order \( 2m-1 \) by the longest path argument in Lemma~\ref{lem-min-deg-force-long-path}. For larger orders than the initial range, use induction on \( n \). We have
\[
    \ar(n-1,\li P{2m})\le\li Lm(n-1)+1
\]
by induction. Thus every representative graph has minimum degree at least
\[
    \li Lm(n)+2-(\li Lm(n-1)+1)=m-1.
\]
By the proof of Lemma~\ref{lem-min-deg-force-long-path}, choose a representative graph \( G \) with a largest possible component and a path of order \( 2m-1 \) in it. In fact \( G \) is connected. Otherwise join the middle vertex of this path to a vertex in another component. The color of the joining edge is represented in the largest component, since otherwise exchanging the two edges enlarges it. One half of the path, including the middle vertex, avoids this color. A longest path starting at the other end of the joining edge in its component has order at least \( m \) by the degree of its last vertex. Thus joining the paths gives the contradiction.

In either case let \( \li v1\cdots\li v{2m-1} \) be the path. Consider a component outside it and start a longest path there at a prescribed vertex having a neighbor on the original path. Write \( h \) for its order. We have \( h\le m-1 \), since we can follow at least \( m \) vertices from the attachment. The last vertex has at least \( m-h \) neighbors on the original path. They are nonconsecutive and avoid its first and last \( h \) positions, by insertion or extension. Thus they occupy exactly the positions
\[
    h+1,h+3,\ldots,2m-1-h.
\]

If \( h\ge2 \), the prescribed vertex also avoids the first and last \( h \) positions. If \( h\le m-2 \), one of its neighbors and a different neighbor of the last vertex are at distance at most two on the original path. Inserting the outside path between them gives at least \( 2m \) vertices. Hence \( h=m-1 \). Write the outside path as \( x_1\cdots x_h \). Both endpoints see only \( \li vm \) on the original path. Since \( x_h \) has no neighbor in the outside component off this path and has degree at least \( h \), it sees all the other \( h-1 \) vertices of the outside path. For \( 2\le i<h \), use the edge \( x_{i-1}x_h \) and reverse the suffix to obtain
\[
    x_1\cdots x_{i-1}x_h x_{h-1}\cdots x_i.
\]
The original outside path ends at \( x_h \). Thus each \( x_i \), \( 2\le i\le h \), ends a longest path from \( x_1 \) on the same vertices. It has no neighbor in the outside component off this path, and by the exact positions above its only neighbor on the original path is \( \li vm \). Its degree is at least \( h \), so it sees all the other vertices of the outside path. Since \( x_1 \) also sees \( \li vm \), these \( h \) vertices together with \( \li vm \) form a clique of order \( m \). If the component had another vertex, some \( x_i \) would have a neighbor in it off the outside path. Follow \( \li v1\cdots\li vm \), traverse the \( h \) vertices ending at this \( x_i \), and append its neighbor. This gives a \( \li P{2m} \), a contradiction.

Replacing either half of the original path by this clique shows by the same argument that the two old halves are also cliques (each displaced half is connected outside the new path and already has \( m-1 \) vertices). Take a host edge joining two of the three cliques away from their common vertex. If its color occurs in one of those two cliques, take just its endpoint there, traverse the other clique up to the common vertex, and then all of the third clique. Otherwise traverse both joined cliques, using their common vertex only at the end, and append a vertex of the third clique by an edge of a different color from the joining edge. Both constructions give a rainbow \( \li P{2m} \).

Thus all outside vertices are singletons seeing exactly the even positions. Choose two such vertices \( x,y \), possible since \( n>2m \). Prepend \( y \) to the original path. If \( y\li v1 \) repeats the color of \( \li v1\li v2 \), start instead with \( \li v1,y,\li v2 \). For any other repeated color, replace the odd-indexed endpoint of its original edge by \( x \), using just one new edge if this endpoint is \( \li v{2m-1} \). All replacement edges are in \( G \) and fresh on the original path. Thus we have a rainbow \( \li P{2m} \), a contradiction.
\end{proof}

\section*{Formal verification}
A Lean 4 formalization of Theorem 1.1, including the explicit matching value, is available at \url{https://github.com/linmuidanya/even-forest-lean}. The formalization is a separate proof of the stated result.

\section*{Acknowledgments}
The author is grateful to Ali Ghalavand for introducing him to anti-Ramsey theory and for the opportunity to collaborate during the early stages of his research in this area.

\section*{Declaration of AI assistance}
The author used ChatGPT and Codex (OpenAI) to explore proof strategies, check intermediate arguments, locate and check references, and draft and revise the manuscript. The author takes responsibility for the content of the manuscript.

\clearpage
\phantomsection
\addcontentsline{toc}{section}{References}
\begingroup
\linespread{1.06}\small
\setlength{\bibsep}{3pt}
\raggedright
\providecommand{\doi}[1]{\href{https://doi.org/#1}{doi:\nolinkurl{#1}}}

\endgroup

\end{document}